\documentclass[11pt,reqno]{amsart}
\usepackage[margin=1.15in]{geometry}
\usepackage{amsmath,amssymb,mathtools,amscd}
\usepackage{hyperref}
\hypersetup{colorlinks=true,linkcolor=blue,citecolor=blue,urlcolor=blue,
  pdftitle={Canonical K-theory comparisons for twisted Lp groupoid algebras}}
\newtheorem{theorem}{Theorem}[section]
\newtheorem{lemma}[theorem]{Lemma}
\newtheorem{proposition}[theorem]{Proposition}
\newtheorem{corollary}[theorem]{Corollary}
\newcommand{\cc}{C_c}
\newcommand{\supp}{\operatorname{supp}}
\newcommand{\id}{\mathrm{id}}
\newcommand{\C}{\mathbb C}
\newcommand{\N}{\mathbb N}
\newcommand{\T}{\mathbb T}
\newcommand{\B}{\mathcal B}
\newcommand{\red}{\mathrm{r}}
\newcommand{\maxi}{\mathrm{max}}
\title{Canonical \texorpdfstring{$K$}{K}-theory comparisons for twisted \texorpdfstring{$L^p$}{Lp} groupoid algebras}
\author{Yeong Chyuan Chung}
\address{School of Mathematics, Jilin University, Changchun 130012, Jilin, P. R. China}
\email{chungyc@jlu.edu.cn}
\date{}
\subjclass[2020]{Primary 46L80, 47L10; Secondary 19K35, 22A22}
\keywords{$L^p$-operator algebras, $K$-theory, \'etale groupoids, twists, a-T-menability, amenability}
\begin{document}
\begin{abstract}
Let $G$ be a locally compact Hausdorff \'etale groupoid which is amenable or admits a continuous locally proper function of negative type. For every locally trivial circle twist over $G$, we show that the canonical maps from the $I$-norm completion of the twisted convolution algebra to its full and then to its reduced $L^p$-operator algebra induce isomorphisms in $K$-theory for all $p\in[1,\infty]$. The same holds for simultaneous completions over arbitrary nonempty sets of exponents. In the amenable case, the full and reduced norms coincide. We do not require second countability. The proof uses equivariant $KK$-theory and auxiliary completions with $C^*$-algebra coefficients. Independently of the amenability and negative-type hypotheses, we establish logarithmic convexity and continuity of the full and reduced norm profiles as functions of $1/p$. Applications include discrete Haagerup groups, uniform Roe algebras of uniformly discrete bounded-geometry metric spaces coarsely embeddable into Hilbert space, and $K$-theoretic invariance under homotopies of twists.
\end{abstract}
\maketitle

\section{Introduction}\label{sec:intro}
Groupoid convolution algebras give rise to full and reduced $L^p$-operator algebras, extending the corresponding $C^*$-algebras at $p=2$; see \cite{GL,BKM}. We study how their $K$-theory depends on the exponent and on the choice of full or reduced norm. Throughout the paper, $K$-theory means topological $K$-theory for Banach algebras. Since operator norms at different exponents need not be comparable, we seek canonical isomorphisms induced by maps from a common Banach algebra completion. Our hypotheses are formulated in terms of amenability and functions of negative type, rather than growth conditions as in \cite{AOP1,AOP2}.

Throughout, $G$ is a locally compact Hausdorff \'etale groupoid with unit space $G^{(0)}$, source map $s$ and range map $r$. Write $G_x=s^{-1}(x)$ and $G^x=r^{-1}(x)$ for $x\in G^{(0)}$. A locally trivial circle twist over $G$ is a central extension
\[
 G^{(0)}\times\T\longrightarrow\Sigma\longrightarrow G
\]
whose quotient map is a locally trivial principal $\T$-bundle. We work with the associated Hermitian Fell line bundle $L\to G$ (see \cite[Example 2.5(iv)]{Kumjian} and \cite[Section 4]{Renault}), obtained from $\Sigma\times\C$ by identifying $(\sigma,z)$ with $(\lambda\sigma,\lambda^{-1}z)$ for $\lambda\in\T$. The fibre over $g$ is a one-dimensional Hilbert space $L_g$, with $\|[\sigma,z]\|=|z|$. Multiplication and involution are given by $[\sigma,z][\tau,w]=[\sigma\tau,zw]$ for composable lifts and $[\sigma,z]^*=[\sigma^{-1},\overline z]$. In particular, multiplication is associative and norm multiplicative, and the unit fibres are canonically $\C$. Left multiplication by a norm-one element of $L_g$ is a unitary $L_h\to L_{gh}$ whenever $g,h$ are composable. The twist is recovered as the groupoid of norm-one elements of $L$. Every arrow has a neighbourhood that is an open bisection on which $L$ admits a continuous norm-one section; see \cite[Definition 4.1 and Lemma 4.2]{BKM}.

The space $\cc(G,L)$ of continuous compactly supported sections is a $*$-algebra for the operations
\[
 (f*k)(g)=\sum_{h\in G^{r(g)}} f(h)k(h^{-1}g),\qquad
 f^*(g)=f(g^{-1})^*.
\]
For $f\in\cc(G,L)$ set
\[
 I_s(f)=\sup_x\sum_{g\in G_x}\|f(g)\|,\qquad
 I_r(f)=\sup_x\sum_{g\in G^x}\|f(g)\|,\qquad
 \|f\|_I=\max\{I_s(f),I_r(f)\}.
\]
Following \cite[Definition 4.4]{BKM}, write $F_I(G,L)$ for the completion in the $I$-norm. For $p\in[1,\infty]$, the full completion $F^p(G,L)$ is defined by the supremum of the norms of $I$-contractive representations on scalar $L^p$-spaces; this agrees with \cite[Definition 5.12 and Theorem 5.13(2), (4)]{BKM}. For $x\in G^{(0)}$, let $\ell^p(G_x,L)$ denote the $\ell^p$-sum of the lines $L_\gamma$, $\gamma\in G_x$. The regular representation $\lambda_x^p$ is given by
\[
 (\lambda_x^p(f)\xi)(\gamma)=\sum_{\eta\in G_x} f(\gamma\eta^{-1})\xi(\eta),
 \qquad \xi\in\ell^p(G_x,L),\ \gamma\in G_x.
\]
The reduced completion $F_\lambda^p(G,L)$ is defined by the supremum of these regular norms; this is the norm of their $\ell^p$-direct sum (with the $\ell^\infty$-product at infinity), as in \cite[Proposition 5.1 and Definition 5.3]{BKM}. At the endpoints the full and reduced norms coincide: the common norms at $1$ and $\infty$ are $I_s$ and $I_r$, respectively \cite[Theorem 5.13(1)]{BKM}. For a nonempty set of exponents $P\subseteq[1,\infty]$, we define the simultaneous full and reduced norms by taking the suprema of the respective norms over $p\in P$, and denote the corresponding completions by $F^P(G,L)$ and $F_\lambda^P(G,L)$. If $\{1,\infty\}\subseteq P$, both simultaneous norms are the $I$-norm. All comparison homomorphisms are induced by the identity on the common section algebra.

We call $G$ topologically amenable if there is a net $(m_i)$ in $C_c(G,[0,1])$ of approximate invariant densities satisfying
\begin{gather*}
 \sum_{\gamma\in G^x}m_i(\gamma)\leq1\qquad(x\in G^{(0)}),\\
 \sum_{\gamma\in G^x}m_i(\gamma)\longrightarrow1
 \quad\text{uniformly on compact sets of units},\\
 \sum_{\gamma\in G^{r(g)}}|m_i(\gamma)-m_i(g^{-1}\gamma)|\longrightarrow0
 \quad\text{uniformly on compact sets of arrows}.
\end{gather*}
This is the range-fibre version of \cite[Definition A.8]{GWY}; see also \cite[Proposition 2.2.13]{ADR}. We use amenability in this sense throughout.

A continuous function $\psi:G\to[0,\infty)$ is of negative type if it is zero on units, symmetric under inversion and, for $g_1,\ldots,g_n$ in a common source fibre and real $t_1,\ldots,t_n$ with $\sum_i t_i=0$, one has
\[
 \sum_{i,j}t_it_j\psi(g_ig_j^{-1})\leq0.
\]
It is locally proper if the map $g\mapsto(\psi(g),r(g),s(g))$ from $G$ to $[0,\infty)\times G^{(0)}\times G^{(0)}$ is proper, or equivalently, if $\{g\in G:r(g),s(g)\in K,\ \psi(g)\leq R\}$ is compact for every compact $K\subseteq G^{(0)}$ and every $R\geq0$. For second-countable groupoids, the existence of a continuous locally proper function of negative type is equivalent to a-T-menability \cite[Section 3 and Proposition 3.8]{Tu}. In this setting, amenability implies a-T-menability \cite[Lemma 3.5]{Tu}, but the converse fails, as nonabelian free groups illustrate. Without countability assumptions, neither of the two hypotheses implies the other in general: an uncountable discrete abelian group is amenable but admits no proper function to $[0,\infty)$, since the compact subsets of a discrete group are finite.

\begin{theorem}\label{thm:main}
Suppose that $G$ is topologically amenable or admits a continuous locally proper function of negative type. For every Fell line bundle $L$ associated to a locally trivial circle twist and every nonempty $P\subseteq[1,\infty]$, the homomorphisms
\[
 F_I(G,L)\longrightarrow F^P(G,L)\longrightarrow F_\lambda^P(G,L)
\]
induce isomorphisms in both degrees of $K$-theory. If $G$ is topologically amenable, the second homomorphism is an isometric isomorphism.
\end{theorem}

In particular, the theorem identifies the $K$-groups of any two of these completions via the maps from $F_I(G,L)$. We also show, without an amenability or negative-type hypothesis, that the full and reduced norm profiles are logarithmically convex and continuous as functions of $1/p$ (Proposition~\ref{prop:convex}). Thus for a nonempty exponent set $P$, the simultaneous norms are the maxima of the corresponding norms at $\inf P$ and $\sup P$.

For discrete groups, Liao and Yu \cite{LY} obtained comparison results using a Banach version of rapid decay. Austad, Ortega and Palmstr\o m \cite{AOP1,AOP2} treated reduced groupoid algebras under polynomial and strong subexponential growth assumptions, respectively; the former also treats continuous cocycle twists in \cite[Appendix A]{AOP1}. For ordinary Roe algebras, Zhang and Zhou \cite{ZZ} proved exponent independence for $1<p<\infty$ in finite asymptotic dimension. Our coarse-geometric application instead concerns uniform Roe algebras, which are the reduced scalar $L^p$-operator algebras of coarse groupoids. Chung's assembly theorem for actions of finite dynamical complexity \cite{ChungDC} raises the corresponding question for crossed products. Theorem~\ref{thm:main} applies, for instance, to uniform Roe algebras of uniformly discrete bounded-geometry metric spaces admitting a coarse embedding into Hilbert space. For discrete Haagerup groups, it gives canonical $K$-theory isomorphisms from the (possibly twisted) $\ell^1$ group algebra to both full and reduced $L^p$ group algebras for all exponents. The full-to-reduced comparison is an $L^p$ analogue of the $K$-theoretic consequence of classical $K$-amenability (see \cite{HK} for the countable Haagerup group case). For amenable locally compact groups, Gardella--Thiel \cite[Theorem 3.7]{GT} established the equality of the full and reduced $L^p$-operator norms for $1<p<\infty$. The corresponding result for twisted group algebras was obtained by Hetland--Ortega \cite[Theorem 5.5]{HO}. Our amenable groupoid norm equality extends the untwisted comparison of Gardella--Lupini \cite[Theorem 6.19]{GL} and the result for twisted crossed products of amenable actions in \cite{BK}. For second-countable Hausdorff groupoids, the case $p=2$ was established by Sims--Williams \cite[Theorem 1]{SW}.
Kwa\'sniewski--Mundey \cite[Problem 2.12]{MK} ask whether amenability implies equality of the full and reduced twisted $L^P$-operator algebra norms in the more general setting allowing non-Hausdorff groupoids.
Our result answers their question in the Hausdorff case, without a second-countability assumption.

For second-countable a-T-menable groupoids, the untwisted comparison between the $I$-norm completion and the reduced $C^*$-algebra already follows from the work of Lafforgue \cite[Propositions 1.5.5 and 1.5.8 and Theorem 1.5.10]{Laf} and Tu \cite{Tu}. Our approach uses auxiliary completions with $C^*$-algebra coefficients and Tu's proper coefficient theorem \cite{Tu}. Related $K$-theory comparison results for unconditional completions with proper coefficients were obtained by Lafforgue \cite[Lemma 1.5.7]{Laf} and Paravicini \cite[Proposition 2.6]{ParBost}. Ordinary $L^p$-operator norms, however, need not be unconditional, since changing the phases of the coefficients can change the operator norm. Consequently, the descent theory for unconditional completions does not directly apply. We instead use the universal property of equivariant $KK$-theory to transport the comparison from proper coefficients, where the norms are equivalent on cutoff subalgebras.

To retain the $L^p$-norm in the groupoid direction and use Hilbert-space representation theory in the coefficient variable, we consider $L^p$-spaces with Hilbert fibres. Related mixed $\ell^p$-$\ell^2$ norms occur in Wang--Xie--Yu--Zhu's work on the coarse Baum--Connes conjecture \cite[Section 3]{WXYZ}. Hilbert-space amplification recovers the scalar reduced norms, and Gaussian realization adapted to circle twists recovers the scalar full norms. In the amenable case, a direct absorption argument suffices for the full-to-reduced comparison.

We first work under the assumption that $G$ is second countable. Section~\ref{sec:mixed} develops the reduced comparison, including the coefficient criterion used later for the full comparison. Section~\ref{sec:spatial} treats spatial representations and the amenable case. Section~\ref{sec:full} develops Gaussian realizations and the full coefficient comparison. Section~\ref{sec:approx} removes the second countability assumption by descending twists to second-countable models and establishes the interpolation result for simultaneous completions. The final section gives the applications.

\section{Reduced coefficient completions}\label{sec:mixed}
Throughout Sections~\ref{sec:mixed}--\ref{sec:full}, $G$ is second countable. We begin with the reduced comparison, which uses only Hilbert-space representations of the coefficient fibres.

Let $D$ be a separable $G$-$C^*$-algebra. Thus $D$ is a $C_0(G^{(0)})$-algebra, equipped with a nondegenerate $*$-homomorphism $C_0(G^{(0)})\to Z(M(D))$, and has fibres
\[
 D_x=D/\overline{C_0(G^{(0)}\setminus\{x\})D},\qquad x\in G^{(0)}.
\]
Write $d(x)$ for the image of $d\in D$ in $D_x$. Let $\mathcal D=\bigsqcup_{x\in G^{(0)}}D_x$ be the associated upper semicontinuous $C^*$-bundle with projection $p_{\mathcal D}$. Then $D\cong\Gamma_0(G^{(0)},\mathcal D)$, the algebra of continuous sections vanishing at infinity; in particular, $x\mapsto\|d(x)\|$ is upper semicontinuous. The pullback along the range map is the bundle
\[
 r^*\mathcal D=\{(g,d)\in G\times\mathcal D:r(g)=p_{\mathcal D}(d)\},
\]
with the subspace topology and projection onto the first coordinate, so its fibre at $g$ is $D_{r(g)}$. Define $s^*\mathcal D$ analogously. The action of $G$ on $D$ is a continuous bundle isomorphism $\alpha:s^*\mathcal D\to r^*\mathcal D$ over $G$, given by $*$-isomorphisms $\alpha_g:D_{s(g)}\to D_{r(g)}$ satisfying $\alpha_{gh}=\alpha_g\alpha_h$ for composable arrows (see \cite[Definition 1.1 and Section 1.3]{BP}).

Consider the fibrewise tensor product $L\otimes r^*\mathcal D$, whose fibre over $g$ is $L_g\otimes_{\C}D_{r(g)}$, with norm determined by $\|l\otimes d\|=\|l\|\|d\|$. Since $L_g$ is one-dimensional, this tensor product is already complete in that norm. On an open bisection $U$ admitting a continuous norm-one section $u$ of $L$, the bundle is identified with $r^*\mathcal D|_U$ via the fibrewise isometries $d\mapsto u(g)\otimes d$. In particular, a section $g\mapsto u(g)\otimes d(g)$ is continuous if and only if $g\mapsto(g,d(g))$ is continuous in the pullback bundle. These local identifications define the topology of the tensor bundle independently of the choice of $u$, since two such sections differ by a continuous circle-valued function.

Write $\cc(G,L;D)$ for the space of continuous compactly supported sections of $L\otimes r^*\mathcal D$. For composable arrows $g,h$, multiplication between the corresponding fibres is determined by
\[
 (l\otimes d)(m\otimes b)=lm\otimes d\alpha_g(b),\qquad
 \begin{gathered}l\in L_g,\quad m\in L_h,\\ d\in D_{r(g)},\quad b\in D_{r(h)}.\end{gathered}
\]
Convolution is defined using this multiplication, and the involution is given fibrewise by $(l\otimes d)^*=l^*\otimes\alpha_{g^{-1}}(d^*)$ for $l\in L_g$, $d\in D_{r(g)}$. For $f\in\cc(G,L;D)$, set
\[
 I_s(f)=\sup_x\sum_{g\in G_x}\|f(g)\|,\qquad
 I_r(f)=\sup_x\sum_{g\in G^x}\|f(g)\|,\qquad
 \|f\|_I=\max\{I_s(f),I_r(f)\}.
\]
A finite partition of unity subordinate to a cover by trivializing open bisections shows that $\cc(G,L;D)$ is spanned by sections of the form
\[
 g\longmapsto\varphi(g)u(g)\otimes d(r(g)),\qquad g\in U,
\]
extended by zero outside $U$, where $U$ is an open bisection, $u$ is a continuous norm-one section of $L|_U$, $\varphi\in C_c(U)$, and $d\in D$. Indeed, $r|_U$ identifies compactly supported coefficient sections over $U$ with compactly supported sections of $\mathcal D|_{r(U)}$, which extend continuously by zero to elements of $D$. One can then choose $\varphi$ equal to one on the support of the given section. We use this observation also for uniform approximation on compact supports.

Fix $p\in[1,\infty]$, $x\in G^{(0)}$, and a Hilbert-space $*$-representation $\pi:D_x\to\B(H_\pi)$. Let
\[
 E_{x,\pi}^p=\left(\bigoplus_{\gamma\in G_x} L_\gamma\otimes_2 H_\pi\right)_{\ell^p},
\]
where $\otimes_2$ denotes the Hilbert-space tensor product. For $f\in\cc(G,L;D)$ define an operator $\Lambda_{x,\pi}^p(f)$ on $E_{x,\pi}^p$ by
\[
 (\Lambda_{x,\pi}^p(f)\xi)(\gamma)=\sum_{\eta\in G_x} A_{\gamma,\eta}(f)\xi(\eta),
 \qquad \xi\in E_{x,\pi}^p,\quad \gamma\in G_x,
\]
where, for the fixed $x$ and $\pi$, $A_{\gamma,\eta}(f)$ is the image of $f(\gamma\eta^{-1})$ under the linear map
\[
 \begin{aligned}
 L_{\gamma\eta^{-1}}\otimes_{\C} D_{r(\gamma)}&\longrightarrow
 \B(L_\eta\otimes_2 H_\pi,L_\gamma\otimes_2 H_\pi),\\
 l\otimes d&\longmapsto M_l\otimes\pi(\alpha_\gamma^{-1}(d)),
 \end{aligned}
\]
with $M_l(v)=lv$ for $v\in L_\eta$. The operator-valued matrix $(A_{\gamma,\eta}(f))_{\gamma,\eta\in G_x}$ has a uniformly bounded number of nonzero entries in each row and column, since $\supp f$ is covered by finitely many open bisections. The regular operators multiply according to convolution, and the row and column sums of the norms $\|A_{\gamma,\eta}(f)\|$ bound their norms by $I_s(f)^{1/p}I_r(f)^{1-1/p}$ (with the row and column estimates at the endpoints). Thus $\Lambda_{x,\pi}^p$ is an $I$-contractive representation, which we call the regular mixed representation associated with $x$ and $\pi$. Set
\[
 m_{\red,p}(f)=\sup_{x,\pi}\|\Lambda_{x,\pi}^p(f)\|,
\]
where the supremum is taken over all $x\in G^{(0)}$ and all Hilbert-space $*$-representations of $D_x$. We can use separable Hilbert-space representations, since $D$ is separable. Throughout Sections~\ref{sec:mixed} and~\ref{sec:full}, all Hilbert-space representations of coefficient $C^*$-algebras are $*$-representations. For each $g\in G$, the norm of the $(g,s(g))$-entry of the regular mixed operator, with a faithful representation of $D_{s(g)}$, equals $\|f(g)\|$ and is bounded by the operator norm. Hence
\begin{equation}\label{eq:redbound}
 \sup_g\|f(g)\|\leq m_{\red,p}(f)\leq\|f\|_I.
\end{equation}
Write $m_{\red,P}=\sup_{p\in P}m_{\red,p}$ and denote the corresponding completion by $M_{\red,P}(D)$. Let $A_I(D)$ be the $I$-norm completion of $\cc(G,L;D)$.

\begin{lemma}\label{lem:scalarred}
For $D=C_0(G^{(0)})$ with its canonical action, $M_{\red,P}(D)=F_\lambda^P(G,L)$ isometrically.
\end{lemma}
\begin{proof}
For nondegenerate $\pi$, after choosing norm-one elements in the line fibres, the operator $\Lambda_{x,\pi}^p(f)$ is identified with the amplification $T\otimes 1_{H_\pi}$ of the scalar regular operator $T=\lambda_x^p(f)$ acting on $\ell^p(G_x)$. Degenerate summands contribute zero. For $1\leq p<\infty$, the bound follows from classical isometric Hilbert-space amplification (cf. the scalar Marcinkiewicz--Zygmund inequality recalled in \cite[Section 3.2]{WXYZ}). Indeed, let $\xi$ be a nonzero finitely supported vector in $\ell^p(G_x;H_\pi)$. Its values span a finite-dimensional Hilbert subspace $H$. The image under the amplified operator also takes values in $H$. Identify $H$ with $\C^n$ via an orthonormal basis, and let $\sigma_n$ be the unitary-invariant probability measure on the unit sphere $S^{2n-1}\subseteq\C^n$. Define
\[
 J:H\longrightarrow L^p(S^{2n-1},\sigma_n),\qquad
 J(v)(z)=c_{n,p}^{-1}\sum_{j=1}^n v_jz_j,
\]
where $v_j$ and $z_j$ denote the coordinates of $v$ and $z$, respectively, and
\[
 c_{n,p}=\left(\int_{S^{2n-1}} |z_1|^p\,d\sigma_n(z)\right)^{1/p}.
\]
By unitary invariance, $J$ is a linear isometry. By linearity, isometry and Tonelli's theorem,
\[
\begin{aligned}
 \|(T\otimes 1_{H_\pi})\xi\|_p^p
 &=\sum_\gamma\Big\|\sum_\eta T_{\gamma,\eta}\xi(\eta)\Big\|^p\\
 &=\int_{S^{2n-1}}\sum_\gamma
   \Big|\sum_\eta T_{\gamma,\eta}J(\xi(\eta))(z)\Big|^p\,d\sigma_n(z)\\
 &\leq\|T\|^p\int_{S^{2n-1}}\sum_\eta|J(\xi(\eta))(z)|^p\,d\sigma_n(z)\\
 &=\|T\|^p\|\xi\|_p^p.
\end{aligned}
\]
Density of finitely supported vectors gives the operator norm bound. For $p=\infty$, we have
\[
 \|(T\otimes 1_{H_\pi})\xi\|_\infty
 \leq\sup_\gamma\sum_\eta |T_{\gamma,\eta}|\,\|\xi\|_\infty
 =\|T\|\,\|\xi\|_\infty,
\]
since the scalar $\ell^\infty$ operator norm equals the supremum of the absolute row sums. The reverse inequality for the reduced norms is obtained by taking the one-dimensional nondegenerate representation of the scalar coefficient fibre. Take suprema over $x$ and $p$.
\end{proof}

\subsection{A coefficient comparison criterion}\label{sec:kk}
To apply the universal property of equivariant $KK$-theory, we seek conditions on the coefficient completions ensuring that their $K$-theory functors are homotopy invariant, split exact and invariant under equivariant full corner embeddings. The criterion below is designed to apply to both the reduced and full mixed coefficient norms.

Let $B(D)$ denote the completion of $\cc(G,L;D)$ in a submultiplicative norm $\nu_D$ satisfying
\begin{equation}\label{eq:bound}
 \sup_g\|f(g)\|\leq\nu_D(f)\leq\|f\|_I.
\end{equation}
For a compactly supported section on the unit space, both bounds in \eqref{eq:bound} equal its norm in $D$, using the canonical identification of the unit line fibres with $\C$. Such coefficient sections are dense in $D$, so there is a canonical isometric homomorphism $D\to B(D)$ extending the inclusion of sections supported on the units.

For $m\in M(D)$, write $m_x\in M(D_x)$ for its image under the multiplier extension of the quotient map $D\to D_x$. A projection $e\in M(D)$ is called invariant if $\alpha_g(e_{s(g)})=e_{r(g)}$ for every $g\in G$, using the multiplier extensions of the fibre isomorphisms. It is full if $\overline{\operatorname{span}}DeD=D$. An invariant projection gives the corner $eDe$ an inherited $G$-$C^*$-algebra structure with fibres $e_xD_xe_x$.

Consider the following three properties of the family of norms:
\begin{enumerate}
\renewcommand{\labelenumi}{(C\arabic{enumi})}
\item Equivariant $C_0(G^{(0)})$-linear $*$-homomorphisms of separable $G$-$C^*$-algebras induce contractive maps on sections, and inclusions of invariant ideals induce isometries.
\item For $m\in M(D)$, the left and right multiplier operations
\begin{equation}\label{eq:multipliers}
 (mf)(g)=m_{r(g)}f(g),\qquad (fm)(g)=f(g)\alpha_g(m_{s(g)})
\end{equation}
are bounded by $\|m\|$. Multiplication by a multiplier acts on the coefficient factor of the line--coefficient tensor product. Local bisection trivializations ensure that these operations preserve compactly supported continuous sections.
\item If $e\in M(D)$ is an invariant full projection, the natural inclusion of corner sections is isometric.
\end{enumerate}
The $I$-norm satisfies these properties directly.

\begin{proposition}\label{prop:functor}
Under the three properties above, the functor $D\mapsto K_*(B(D))$ is homotopy invariant and split exact, and sends equivariant inclusions of invariant full multiplier corners to isomorphisms. The comparison $A_I(D)\to B(D)$ induces a natural transformation on $K$-theory.
\end{proposition}
\begin{proof}
\emph{Functoriality, naturality and split exactness.} Condition (C1) gives functoriality of the assignment $D\mapsto B(D)$. Write $\iota_D:A_I(D)\to B(D)$ for the canonical comparison. For an equivariant $*$-homomorphism $\varphi:D\to E$, the diagram
\[
\begin{CD}
 A_I(D) @>{\iota_D}>> B(D)\\
 @V{A_I(\varphi)}VV @VV{B(\varphi)}V\\
 A_I(E) @>{\iota_E}>> B(E)
\end{CD}
\]
commutes, since both compositions agree on $\cc(G,L;D)$, applying the same fibre map $l\otimes d\mapsto l\otimes\varphi_{r(g)}(d)$ at each $g$. Applying $K$-theory shows that the comparison homomorphisms induce a natural transformation from $K_*(A_I(-))$ to $K_*(B(-))$.

If $0\to J\to D\xrightarrow{q}C\to0$ admits an equivariant $*$-homomorphic section $s$, the map $1-sq$ on sections has image in the ideal section algebra. It extends boundedly to the completions, since the maps induced by $q$ and $s$ are contractive and the ideal inclusion is isometric. Thus the completed sequence is split exact, and topological $K$-theory is split exact.

\emph{Homotopy invariance.} For a coefficient homotopy $D\to C([0,1],E)$, evaluation of any compactly supported section in the latter coefficient algebra varies continuously in $I$-norm. To see this, reduce to finitely many trivializing bisections, as above, and use the supremum norm continuity of the coefficient sections in the interval variable. By contractivity of evaluation, the same holds for all elements of each completion. This gives a Banach algebra homotopy and proves homotopy invariance.

\emph{Invariant corners.} Let $e\in M(D)$ be an invariant full projection. By (C2) it gives a bounded idempotent multiplier of $B(D)$, and (C3) identifies $B(eDe)$ isometrically with $eB(D)e$, since multiplication by $e$ on both sides maps the section algebra onto the corner section algebra.

To see fullness after completion, let $f$ be compactly supported in a trivializing bisection $U$ with continuous norm-one section $u$. Write $f(g)=u(g)\otimes d(r(g))$ on $U$, where $d\in D$ is supported in a compact subset of $r(U)$. By fullness of $e$, for any $\varepsilon>0$ choose $d_i,b_i\in D$ such that $\|d-\sum_i d_i e b_i\|<\varepsilon$. Choose $0\leq\chi\leq1$ in $C_c(r(U))$ equal to one on the support of $d$. For each $i$, let $h_i$ be the section defined on $U$ by
\[
 h_i(g)=u(g)\otimes\chi(r(g))b_i(r(g))
\]
and extended by zero off $U$. Then $h_i\in\cc(G,L;D)$. Viewing $d_i$ as an element of $B(D)$ via the canonical inclusion of $D$, the product $d_i e h_i$ is the section on $U$ given by
\[
 (d_i e h_i)(g)=u(g)\otimes\chi(r(g))d_i(r(g))e_{r(g)}b_i(r(g)),
\]
and is zero off $U$. This follows from the unit-supported multiplication formula, extended by continuity from compactly supported coefficients. Since $\chi d=d$, $0\leq\chi\leq1$, and the $I$-norm of a section supported on a bisection equals its supremum norm, we have
\[
 \Big\|f-\sum_i d_i e h_i\Big\|_I
 \leq\Big\|d-\sum_i d_i e b_i\Big\|<\varepsilon.
\]
Thus $f$ belongs to the closure of the span of $B(D)eB(D)$, by \eqref{eq:bound}. Density of finite sums of such sections proves $\overline{\operatorname{span}}B(D)eB(D)=B(D)$. A contractive approximate identity of $D$, viewed on the units, is a two-sided approximate identity of $B(D)$: left convergence is checked on the same bisection sections and right convergence by applying the section involution in the $I$-norm. The estimate \eqref{eq:bound} then gives convergence in the completion norm.

Put $B=B(D)$ and identify $C=B(eDe)$ with $eBe$ via the isometric identification above. The compression of the bounded approximate identity of $B$ gives one for $C$. The closed bimodules $Be$ and $eB$, with multiplication pairings, give a nondegenerate Banach Morita equivalence: fullness on the $B$ side was just proved, and $\overline{\operatorname{span}}eBBe=C$ follows from the approximate identity. The associated linking algebra is
\[
 \mathcal L=\begin{pmatrix}B&Be\\eB&C\end{pmatrix}\subseteq M_2(B),
\]
with the sum norm on entries, equivalent to the usual matrix norm. By Morita invariance of Banach algebra $K$-theory \cite{ParMorita}, both corner inclusions into $\mathcal L$ induce isomorphisms. The composite $B\to\mathcal L\to M_2(B)$ is the standard matrix corner, so $\mathcal L\to M_2(B)$ also induces an isomorphism. The composite $C\to\mathcal L\to M_2(B)$ is the inclusion $C\to B$ followed by the other standard matrix corner. Thus the original inclusion $C\to B$ induces an isomorphism, as required.
\end{proof}

By the universal property of groupoid equivariant $KK$-theory \cite[Propositions A.3 and A.4]{PY}, every homotopy-invariant, split-exact functor from the category of separable (trivially graded) $G$-$C^*$-algebras to an additive category which sends equivariant full multiplier corner embeddings to isomorphisms factors through $KK^G$. Indeed, for a countably generated full equivariant Hilbert $A$-module $E$, the canonical inclusions of $A$ and $\mathcal K(E)$ into $\mathcal K(A\oplus E)$ are such corner embeddings, so the functor satisfies the stability axiom. Here factorization through $KK^G$ means that the functor extends to the equivariant Kasparov category, with equivariant $*$-homomorphisms acting through their Kasparov classes. In particular, it sends $KK^G$-equivalences to isomorphisms.

\begin{lemma}\label{lem:proper}
If $D$ is a proper $G$-$C^*$-algebra and $B(D)$ satisfies \eqref{eq:bound}, the map $A_I(D)\to B(D)$ induces a $K$-theory isomorphism.
\end{lemma}
\begin{proof}
The idea is to cut down by compactly supported functions on a proper $G$-space. The resulting sections are supported in compact subsets of $G$ on which the $I$-norm is controlled by the supremum norm.

Properness means that there is a proper locally compact Hausdorff $G$-space $Y$ with anchor map $a_Y:Y\to G^{(0)}$ and a nondegenerate equivariant central action of $C_0(Y)$ on $D$ (cf. \cite[Definition 3.1]{BP}). For $0\leq h\leq1$ in $C_c(Y)$ let
\[
 B_h=\{f\in\cc(G,L;D): hf=f=fh\},
\]
where the multiplications are as in \eqref{eq:multipliers}. This is a subalgebra. Put $K=\supp h$. If $f(g)\ne0$ for $f\in B_h$, then $f(g)=h_{r(g)}f(g)\alpha_g(h_{s(g)})$. The two central multipliers on the range fibre are induced by the restrictions of $h$ and $h\circ g^{-1}$ to the corresponding fibre of $Y$. Their product cannot be zero, since otherwise the displayed equality would give $f(g)=0$. Thus $g\in C_K$, where
\[
 C_K=\{g\in G:\text{there exists }y\in K\text{ with }s(g)=a_Y(y)\text{ and }gy\in K\}.
\]
By properness of the action, the set
\[
 \{(g,y)\in G\times Y:s(g)=a_Y(y),\ y\in K,\ gy\in K\}
\]
is compact, being the inverse image of $K\times K$ under the proper action map $(g,y)\mapsto(gy,y)$. Its image under the projection onto $G$ is $C_K$, which is therefore compact. Cover $C_K$ by $N_K$ open bisections. Consequently, for $f\in B_h$,
\[
 \|f\|_I\leq N_K\sup_g\|f(g)\|\leq N_K\nu_D(f).
\]
By \eqref{eq:bound}, the two norms are equivalent on this subalgebra, so the two closures of $B_h$ are canonically isomorphic as Banach algebras.

The family of subalgebras $B_h$ is directed under inclusion: given $h_1$ and $h_2$, choose $0\leq h\leq1$ in $C_c(Y)$ equal to one on $\supp h_1\cup\supp h_2$. Then $hh_i=h_i$ for $i=1,2$, so both $B_{h_1}$ and $B_{h_2}$ are contained in $B_h$. Their union is dense in $I$-norm. In fact, a compactly supported approximate identity $k$ of $C_0(Y)$ gives $kfk\to f$ in $I$-norm: reduce to finitely many bisection sections and use nondegeneracy of the central action on $D$, on the left and the right. Choose $h$ equal to one on $\supp k$, so that $kfk\in B_h$. Density in the completion norm follows from \eqref{eq:bound}. Continuity of Banach algebra $K$-theory under directed limits proves the claim.
\end{proof}

\begin{theorem}[Coefficient comparison]\label{thm:criterion}
Suppose that $G$ is amenable or a-T-menable. If the family $B(D)$ satisfies \eqref{eq:bound} and conditions (C1)--(C3), then the canonical homomorphism $\iota_D:A_I(D)\to B(D)$ induces a $K$-theory isomorphism for every separable $G$-$C^*$-algebra $D$.
\end{theorem}
\begin{proof}
Write $\theta_D=K_*(\iota_D)$. To retain naturality of the comparison after passing to $KK^G$, consider the arrow category of $\mathbb Z/2$-graded abelian groups. Its objects are degree-preserving homomorphisms $u:A\to B$ and its morphisms from $u$ to $v:A'\to B'$ are pairs of degree-preserving homomorphisms $(a,b)$ satisfying $bu=va$. Addition, composition and biproducts are defined componentwise, and the zero object is $0\to0$. In particular this is an additive category.

Proposition~\ref{prop:functor} gives a functor to this category,
\[
 D\longmapsto\big[K_*(A_I(D))\xrightarrow{\theta_D}K_*(B(D))\big].
\]
Its homotopy invariance, split exactness and invariance under equivariant full multiplier corner embeddings follow componentwise from Proposition~\ref{prop:functor}, for both the $I$-norm and $\nu_D$. The universal property of $KK^G$ therefore gives a factorization through $KK^G$.

By Tu's theorem \cite{Tu}, in the form recalled in \cite[Theorem 3.7 and Corollaries 3.8, 3.15]{BP}, $C_0(G^{(0)})$ is $KK^G$-equivalent to a proper separable $G$-$C^*$-algebra $Q$ under the stated hypotheses. The balanced maximal tensor product $D'=D\otimes_{C_0(G^{(0)})}Q$ is proper and $KK^G$-equivalent to $D$ (see \cite[Corollary 3.8]{BP}). Applying the arrow-valued functor to a $KK^G$-equivalence from $D$ to $D'$ gives a commutative diagram
\[
\begin{CD}
 K_*(A_I(D)) @>{\theta_D}>> K_*(B(D))\\
 @V{\cong}VV @VV{\cong}V\\
 K_*(A_I(D')) @>{\theta_{D'}}>> K_*(B(D')).
\end{CD}
\]
Since $D'$ is proper, $\theta_{D'}$ is an isomorphism by Lemma~\ref{lem:proper}. Consequently $\theta_D$ is an isomorphism.
\end{proof}

\subsection{Application to the reduced norms}
\begin{theorem}\label{thm:reducedsc}
Suppose that $G$ is amenable or a-T-menable. For every separable $G$-$C^*$-algebra $D$ and every nonempty $P\subseteq[1,\infty]$, the homomorphism $A_I(D)\to M_{\red,P}(D)$ induces a $K$-theory isomorphism. In particular, taking $D=C_0(G^{(0)})$ with its canonical action, the reduced comparison $F_I(G,L)\to F_\lambda^P(G,L)$ induces a $K$-theory isomorphism.
\end{theorem}
\begin{proof}
Taking the supremum over $p\in P$ in \eqref{eq:redbound} shows that $m_{\red,P}$ satisfies the norm estimate \eqref{eq:bound}. We verify conditions (C1)--(C3). Let $\varphi:D\to E$ be an equivariant coefficient homomorphism and let $\varphi_*$ denote the induced map on sections. For every representation $\pi$ of $E_x$, equivariance gives
\[
 \Lambda_{x,\pi}^p(\varphi_*f)=\Lambda_{x,\pi\circ\varphi_x}^p(f).
\]
Taking suprema gives contractivity.

For an invariant ideal $J\triangleleft D$, a representation of $D_x$ restricts to a representation of $J_x$ on its essential subspace and vanishes on the orthogonal complement when applied to $J_x$. Conversely, every nondegenerate representation of $J_x$ extends uniquely to $D_x$. Since $J$ is invariant, the coefficients appearing in the regular matrix formula for $f\in\cc(G,L;J)$ belong to $J_x$. Restriction and extension of representations therefore give the two opposite norm inequalities, establishing (C1).

On $E_{x,\pi}^p$, let $M_{x,\pi}(m)$ denote the diagonal operator representing $m\in M(D)$, with entries $1_{L_\gamma}\otimes\pi(\alpha_{\gamma^{-1}}(m_{r(\gamma)}))$, using the multiplier extension of $\pi$ on its essential subspace and zero on the orthogonal complement. The regular matrix formula gives
\[
 \begin{aligned}
 \Lambda_{x,\pi}^p(mf)&=M_{x,\pi}(m)\Lambda_{x,\pi}^p(f),\\
 \Lambda_{x,\pi}^p(fm)&=\Lambda_{x,\pi}^p(f)M_{x,\pi}(m).
 \end{aligned}
\]
The latter identity uses $\alpha_{\gamma^{-1}}\circ\alpha_{\gamma\eta^{-1}}=\alpha_{\eta^{-1}}$. Since $\|M_{x,\pi}(m)\|\leq\|m\|$, this gives (C2).

For an invariant full projection $e\in M(D)$, we have $\alpha_{\gamma^{-1}}(e_{r(\gamma)})=e_x$ whenever $\gamma\in G_x$. Restricting to the essential subspace of $\pi$, the diagonal multiplier representing $e$ has entries $1_{L_\gamma}\otimes\pi(e_x)$. For a corner section $f$, the matrix formula therefore identifies $\Lambda_{x,\pi}^p(f)$ on the $\ell^p$-sum of $L_\gamma\otimes_2\pi(e_x)H_\pi$ with the regular mixed representation for the restricted coefficient representation of $e_xD_xe_x$; the operator vanishes on the complementary summands.

Conversely, let $\rho:e_xD_xe_x\to\B(H_\rho)$ be a nondegenerate $*$-representation. View $D_xe_x$ as a right Hilbert $e_xD_xe_x$-module with inner product $\langle de_x,be_x\rangle=e_xd^*be_x$. Left multiplication defines a nondegenerate representation $\pi$ of $D_x$ on the interior tensor product $H_\pi=D_xe_x\otimes_\rho H_\rho$. The range of $\pi(e_x)$ is naturally $(e_xD_xe_x)\otimes_\rho H_\rho$, and the map
\[
 V:(e_xD_xe_x)\otimes_\rho H_\rho\longrightarrow H_\rho,\qquad
 b\otimes\xi\longmapsto\rho(b)\xi
\]
is isometric by the inner product formula and surjective by nondegeneracy of $\rho$. It intertwines the restriction of $\pi$ on this range with $\rho$. Applying this unitary on the coefficient factor in every regular fibre gives the reverse norm inequality for corner sections. Thus the corner norms agree, giving (C3). All these properties pass to the supremum over $P$, so the first assertion follows from Theorem~\ref{thm:criterion}. The second follows by taking $D=C_0(G^{(0)})$ with its canonical action and applying Lemma~\ref{lem:scalarred}.
\end{proof}

\section{Spatial representations and the amenable case}\label{sec:spatial}
To treat the full completions we need representations that are not confined to the regular fibres. We use nonsingular Borel actions to describe the weighted composition operators arising from spatial disintegration (cf. \cite[Sections 3 and 5]{GL} for untwisted disintegration and \cite[Section 5.1]{BKM} for the twisted spatial covariant representations). For the amenable case we need only the spatial norming result for $p\ne2$.

\subsection{Measured actions and spatial representations}
For $p\ne2$, spatial isometries on scalar $L^p$-spaces are described by nonsingular transformations and scalar phases. We express the spatial covariant representations of the twisted groupoid in these terms, so that they can later be compared with representations on measurable Hilbert fields.

Let $W$ be a standard Borel space with a $\sigma$-finite Borel measure $\mu$. A Borel action of $G$ on $W$ consists of a Borel anchor $a:W\to G^{(0)}$ and a Borel map $(g,v)\mapsto gv$ on $G*W=\{(g,v):s(g)=a(v)\}$ satisfying the groupoid action axioms. For an open bisection $U$, put $W_U^s=a^{-1}(s(U))$ and $W_U^r=a^{-1}(r(U))$. Let $b_U:W_U^s\to W_U^r$ be the Borel bijection given by $b_U(v)=gv$, where $g\in U$ is the unique arrow with $s(g)=a(v)$. The action is nonsingular if
\[
 (b_U)_*(\mu|_{W_U^s})\sim\mu|_{W_U^r}
\]
for every open bisection $U$, where $\sim$ denotes mutual absolute continuity. Equivalently, $\mu$ is quasi-invariant on the unit space of the Borel transformation groupoid $G\ltimes W$ (cf. \cite[Section 3.1]{GL}). We refer to these data as a measured action.

Starting with a countable basis of trivializing open bisections, we adjoin $G^{(0)}$ and close the family under products, inverses and finite intersections. The resulting family $\mathcal U$ is still countable and is a basis; the closure operations preserve the existence of continuous norm-one sections. Nonsingularity on $\mathcal U$ implies nonsingularity on all open bisections, by a countable cover. We will use the following observation about almost-everywhere identities. Given countably many identities on the domains of the partial bijections, let $N$ be the union of their exceptional Borel null sets. The saturation
\[
 \operatorname{Sat}(N)=\bigcup_{U\in\mathcal U}b_U(N\cap W_U^s)
\]
is null by countability and nonsingularity, and is invariant by closure under products and inverses. Thus on its invariant conull complement all the indicated identities hold simultaneously.

For $U\in\mathcal U$, the Radon--Nikodym derivative on the range domain is
\[
 J_U=\frac{d(b_U)_*(\mu|_{W_U^s})}{d(\mu|_{W_U^r})}.
\]
By nonsingularity these two $\sigma$-finite measures are mutually absolutely continuous. Hence $J_U$ exists, with $0<J_U<\infty$ almost everywhere on $W_U^r$. For $g\in U$ and $a(w)=r(g)$, put $J(g,w)=J_U(w)$. For $U,V\in\mathcal U$, the partial bijections agree on $W_{U\cap V}^s$, so their derivatives agree almost everywhere on $W_{U\cap V}^r$. Also, $b_{UV}=b_U\circ b_V$ on the domain of the composition, and the Radon--Nikodym chain rule gives $J_{UV}(w)=J_U(w)J_V(b_U^{-1}(w))$ on the range of this composition, almost everywhere. By the preceding null-set argument, we may restrict to an invariant conull Borel subset on which the derivatives are positive and finite, the overlap identities hold, and $J_{G^{(0)}}=1$ and the chain rules hold. Thus $J(g,w)$ is a well-defined Borel function on $\{(g,w):a(w)=r(g)\}$ and
\[
 J(gh,w)=J(g,w)J(h,g^{-1}w)
\]
for composable $g,h$ with $a(w)=r(g)$.

For a nonnegative Borel function $\Phi$ on $\{(g,w):a(w)=r(g)\}$, the change-of-variables identity is
\begin{equation*}\tag{CV}\label{eq:changevar}
 \int_W\sum_{g\in G^{a(w)}}\Phi(g,w)J(g,w)\,d\mu(w)
 =\int_W\sum_{g\in G_{a(v)}}\Phi(g,gv)\,d\mu(v).
\end{equation*}
If $\Phi$ vanishes outside $U$ in the groupoid variable, apply the defining identity
\[
 \int_{W_U^r}FJ_U\,d\mu=\int_{W_U^s}F\circ b_U\,d\mu
\]
to $F(w)=\Phi((r|_U)^{-1}(a(w)),w)$. For general $\Phi$, partition $G$ into disjoint Borel subsets of the bisections in the countable cover $\mathcal U$ and apply the preceding identity to each summand. Summing by monotone convergence gives \eqref{eq:changevar}.

Write $q:\Sigma\to G$ for the twist projection. Its pullback along $(g,v)\mapsto g$ from $G\ltimes W$ to $G$ consists of the pairs $(\sigma,v)$ with $s(q(\sigma))=a(v)$. The associated Fell line over $(g,v)$ is canonically $L_g$. A one-dimensional unitary representation of the pullback twist on $W\times\C$ is multiplication by a Borel function $\chi(\sigma,v)\in\T$ satisfying the representation identity. We require the central circle to act by scalar multiplication, that is, $\chi(\lambda\sigma,v)=\lambda\chi(\sigma,v)$. A measurable field of one-dimensional Hilbert spaces may be measurably trivialized, so it suffices to use this trivial bundle.

For $q(\sigma)=g$ and $a(w)=r(g)$, set
\[
 c(g,w)([\sigma,z])=z\chi(\sigma,g^{-1}w).
\]
The central character ensures that this is independent of the representative of $[\sigma,z]$. Thus $c(g,w):L_g\to\C$ is a complex linear unitary isomorphism, and the representation identity becomes
\[
 c(gh,w)(lm)=c(g,w)(l)c(h,g^{-1}w)(m).
\]
Conversely, such a measurable collection of unitary maps determines the representation by $\chi(\sigma,v)=c(q(\sigma),q(\sigma)v)([\sigma,1])$. Here measurability means that in each local continuous norm-one section $u$ on a trivializing bisection, $(g,w)\mapsto c(g,w)(u(g))$ is Borel on the corresponding range domain; this condition is independent of the choice of $u$. We call such a collection a phase for $L$ on $W$. Writing $1_x^L$ for the canonical identity in $L_x$ at a unit $x$, multiplicativity and unitarity imply $c(x,w)(1_x^L)=1$ when $a(w)=x$. Similarly, $ll^*=\|l\|^2 1_{r(g)}^L$ gives
\[
 c(g^{-1},g^{-1}w)(l^*)=\overline{c(g,w)(l)}\qquad(l\in L_g).
\]

A measurable field of separable Hilbert spaces $(H_w)_{w\in W}$ has a fundamental sequence of measurable vector fields $(v_m)$, meaning that the vectors $v_m(w)$ have dense linear span in $H_w$ at each $w$. A vector field $\xi$ is measurable if and only if $w\mapsto\langle\xi(w),v_m(w)\rangle$ is measurable for every $m$. Similarly, measurability of a field of bounded operators $A_w:H_w\to H_w$ can be checked by testing $w\mapsto\langle A_wv_m(w),v_n(w)\rangle$ for all $m,n$. For operators between two measurable fields, use a fundamental sequence in each field. Conversely, a countable family of fibre vectors with dense linear span and measurable pairwise inner products determines a measurable Hilbert field.

The twisted version of the usual integrated representation construction (cf. \cite[Definition 3.10]{GL}) gives, for $f\in\cc(G,L)$ and $\xi\in L^p(W,\mu)$,
\begin{equation}\label{eq:scalarspatial}
 (T_p(f)\xi)(w)=\sum_{g\in G^{a(w)}} c(g,w)(f(g))J(g,w)^{1/p}\xi(g^{-1}w).
\end{equation}
Since $\supp f$ is covered by finitely many open bisections, the number of nonzero summands is uniformly bounded in $w$. We use the convention $1/\infty=0$. Nonsingularity and the countable bisection cover ensure that the formula is independent, almost everywhere, of the representative of $\xi$. We record the norm estimate also for the Hilbert-valued operators used in Section~\ref{sec:full}. Let $(H_w)$ be a measurable field of separable Hilbert spaces and $A(g,w):H_{g^{-1}w}\to H_w$ a measurable operator field, with $\|A(g,w)\|\leq k(g)$ for a bounded nonnegative Borel function $k$ of compact support. Put
\[
 (T\xi)(w)=\sum_{g\in G^{a(w)}}J(g,w)^{1/p}A(g,w)\xi(g^{-1}w).
\]
Write $I_s(k),I_r(k)$ for the corresponding source and range sums. For $1<p<\infty$, the triangle inequality and weighted H\"older's inequality give
\[
 \|(T\xi)(w)\|^p\leq I_r(k)^{p-1}
 \sum_{g\in G^{a(w)}}k(g)J(g,w)\|\xi(g^{-1}w)\|^p.
\]
Integrating and using \eqref{eq:changevar} gives $\|T\xi\|_p^p\leq I_r(k)^{p-1}I_s(k)\|\xi\|_p^p$. The same change of variables gives the bound $I_s(k)$ at $p=1$, and the pointwise row estimate gives $I_r(k)$ at $p=\infty$. In particular, with $H_w=\C$, $A(g,w)=c(g,w)(f(g))$ and $k(g)=\|f(g)\|$, we obtain
\begin{equation}\label{eq:schur}
 \|T_p(f)\|\leq I_s(f)^{1/p} I_r(f)^{1-1/p}\leq\|f\|_I,
\end{equation}
with the stated interpretations at the endpoints (cf. \cite[Theorem 5.5]{BKM}). Write $G^{(2)}=\{(g,h):s(g)=r(h)\}$. By the phase and Radon--Nikodym identities,
\begin{align*}
 (T_p(f)T_p(k)\xi)(w)
 &=\sum_{\substack{(g,h)\in G^{(2)}\\r(g)=a(w)}}
 c(gh,w)(f(g)k(h))J(gh,w)^{1/p}\xi((gh)^{-1}w)\\
 &=\sum_{t\in G^{a(w)}}c(t,w)((f*k)(t))J(t,w)^{1/p}\xi(t^{-1}w).
\end{align*}
In the last equality we regroup the terms by $t=gh$ and use the convolution formula. Hence $T_p(f)T_p(k)=T_p(f*k)$.

\begin{lemma}[Norming spatial representations]\label{lem:spatial}
For $1<p<\infty$ and $f\in\cc(G,L)$,
\[
 \|f\|_{F^p(G,L)}=\sup_{(W,a,\mu,c)}\|T_p(f)\|,
\]
where the supremum is over measured actions and phases as above, and $T_p$ is given by \eqref{eq:scalarspatial}.
\end{lemma}
\begin{proof}[Proof for $p\ne2$]
By \cite[Theorem 5.13(5) and Remark 5.14]{BKM}, the full norm is normed by nondegenerate representations on standard $\sigma$-finite measure spaces. By \cite[Propositions 5.16 and 5.18 and Theorem 5.19(2)]{BKM}, each such representation admits a spatial covariant triple for a twisted inverse semigroup action modeling $(G,L)$. Use the countable wide inverse semigroup $\mathcal U$ of trivializing bisections, which models the twisted groupoid by \cite[Lemmas 4.17 and 4.21]{BKM}, with chosen norm-one sections that agree with the canonical identity section on every idempotent bisection.

We pass from the spatial triple to a measured action and phase in three steps.

\emph{Anchor and domains.} The coefficient representation $\pi$ acts by multiplication (cf. \cite[Theorem 2.13]{BKM}). To obtain a Borel anchor, choose a countable norm-dense $*$-subalgebra $\mathcal A_0$ of $C_0(G^{(0)})$ over $\mathbb Q+i\mathbb Q$ and Borel representatives for the multiplication functions of its elements. Outside a common null set, these representatives satisfy all the algebraic identities over $\mathbb Q+i\mathbb Q$ and the contractive bound pointwise. Evaluation at each remaining point of $W$ thus extends to a bounded complex-linear multiplicative functional on $C_0(G^{(0)})$. Nondegeneracy and a sequential approximate identity ensure that these functionals are nonzero almost everywhere (the coefficient approximate identity is also an approximate identity for the scalar completion by \cite[Lemma 4.11]{BKM}); their corresponding points define a Borel map $a$ (a countable family of continuous functions generates the Borel structure of $G^{(0)}$), with $\pi(f)\xi(w)=f(a(w))\xi(w)$ almost everywhere for $f\in C_0(G^{(0)})$. For an idempotent bisection $V\subseteq G^{(0)}$, the essential subspace of $\pi|_{C_0(V)}$ is $L^p(D_V,\mu)$ by the proof of \cite[Proposition 5.18]{BKM}, where $D_V$ is the domain of the partial identity. The same essential subspace is $L^p(a^{-1}(V),\mu)$ by pullback and an approximate identity of $C_0(V)$. Hence $D_V=a^{-1}(V)$ modulo null sets. Applying this to $U^{-1}U$ and $UU^{-1}$ identifies the source and range domains of $U$ with $a^{-1}(s(U))$ and $a^{-1}(r(U))$ modulo null sets.

\emph{Partial transformations.} Since the measure space is standard, the partial measure-algebra automorphisms of the triple are induced, modulo null sets, by nonsingular Borel bijections between conull Borel subsets of the indicated domains and ranges (see \cite[Theorem 343B, Proposition 343F and Corollary 343G]{Fremlin}). Covariance gives the anchor relation
\[
 a(b_Uw)=r((s|_U)^{-1}(a(w))).
\] The inverse-semigroup product identity gives composition, and $U\cap V=U\,s(U\cap V)=V\,s(U\cap V)$ gives agreement of the transformations on the preimage of $s(U\cap V)$.

\emph{Gluing.} Write $u_U$ for the chosen norm-one section and $\omega_U$ for the corresponding circle-valued function of the spatial triple. For composable $g\in U$, $h\in V$, let $\kappa(U,V)$ be the continuous multiplier on $r(UV)$ given by
\[
 u_U(g)u_V(h)=\kappa(U,V)(r(g))u_{UV}(gh).
\]
Applying (SCT3) of \cite[Definition 5.17]{BKM} with a sequential approximate identity of $C_0(r(UV))$ gives
\[
 \omega_U(w)\omega_V(b_U^{-1}w)=\kappa(U,V)(a(w))\omega_{UV}(w)
\]
almost everywhere on $W_{UV}^r$. For an idempotent $E$, this gives $\omega_E^2=\omega_E$, hence $\omega_E=1$ on $a^{-1}(E)$. If $K=U\cap V$ and $E=s(K)$, then $UE=VE=K$. Thus the identities for $(U,E)$ and $(V,E)$ show that the phases transform by the same circle-valued transition functions as the chosen norm-one sections.

All these relations can be checked on countably many data, using a countable separating family for the anchor relations. Remove the exceptional Borel null sets (including the missing parts of the source and range domains) and their images under all finite compositions of the countably many nonsingular partial bijections and their actual inverses. This is still a null set. On the remaining conull domain, the action of an arrow is defined using any bisection containing it, and the intersection relation makes this independent of choice. For $g\in U$, $a(w)=r(g)$ and $l=z u_U(g)$, put $c(g,w)(l)=z\omega_U(w)$. The restriction relations make this independent of $U$, and the product relation gives the phase identity. Measurability of the action and phase follows from the countable cover.

For $f(g)=d(r(g))u_U(g)$ supported in $U$, the integrated operator of the triple is $\pi(d)v_U$ by \cite[Propositions 4.23 and 5.18]{BKM}; its value on $\xi$ at $w\in W_U^r$ is $d(a(w))\omega_U(w)J_U(w)^{1/p}\xi(b_U^{-1}w)$. This is precisely \eqref{eq:scalarspatial} for $f$, and finite bisection decompositions give the general formula. Conversely, this formula is $I$-contractive by \eqref{eq:schur}.
\end{proof}

The case $p=2$ of Lemma~\ref{lem:spatial} is proved in Section~\ref{sec:full}, after the Gaussian realization of unitary representations.

\subsection{The amenable case}
We extend the norm comparisons for amenable groupoids in \cite[Definition 6.17 and Theorem 6.19]{GL} and for twisted crossed products of amenable actions in \cite{BK}. Together with Theorem~\ref{thm:reducedsc}, the following lemma gives the full $K$-theory comparison for amenable groupoids in the second-countable case.

\begin{lemma}\label{lem:amenable}
If $G$ is amenable, then $F^p(G,L)=F_\lambda^p(G,L)$ isometrically for every $p\in[1,\infty]$.
\end{lemma}
\begin{proof}
For $p=1,\infty$ use \cite[Theorem 5.13(1)]{BKM}. The case $p=2$ follows from the amenability theorem for separable Fell bundles over second-countable Hausdorff groupoids \cite[Theorem 1]{SW}. Fix $1<p<\infty$, $p\ne2$, and write $q=p/(p-1)$. Choose a net $(m_i)$ of approximate invariant densities as in Section~\ref{sec:intro}.
Following the approximate invariant $p$-mean construction in \cite[Definition 6.17 and Remark 6.18]{GL}, put
\[
 k_i(g)=\sum_{\gamma\in G^{r(g)}}m_i(\gamma)^{1/q}m_i(g^{-1}\gamma)^{1/p}.
\]
By H\"older's inequality and $|a^{1/p}-b^{1/p}|^p\leq|a-b|$ for $a,b\geq0$, $0\leq k_i\leq1$ and
\[
 \left|k_i(g)-\sum_{\gamma\in G^{r(g)}}m_i(\gamma)\right|
 \leq\left(\sum_{\gamma\in G^{r(g)}}|m_i(g^{-1}\gamma)-m_i(\gamma)|\right)^{1/p}.
\]
Thus $k_i\to1$ uniformly on compact subsets. Each $k_i=m_i^{1/q}*(m_i^{1/p})^*$ is continuous and compactly supported, so $k_if\to f$ in $I$-norm for every $f\in\cc(G,L)$.

Fix a measured action and phase as in \eqref{eq:scalarspatial}. We will factor the operator $T_p(k_if)$ through an enlarged space $E$, as in the diagram
\[
\begin{CD}
 L^p(W,\mu) @>{T_p(k_if)}>> L^p(W,\mu)\\
 @V{A_i}VV @AA{B_i}A\\
 E @>{S_f}>> E.
\end{CD}
\]
The maps $A_i,B_i$ will be contractions obtained from $m_i$, while a change of coordinates will identify $S_f$ with a field of regular representations. These two facts yield the desired norm estimate as $k_if\to f$.

Let $E$ be the scalar $L^p$-space on $\{(w,\gamma):a(w)=r(\gamma)\}$ for the measure obtained by integrating counting measure on the range fibres against $\mu$. Define contractions $A_i:L^p(W,\mu)\to E$ and $B_i:E\to L^p(W,\mu)$ by
\[
 (A_i\xi)(w,\gamma)=m_i(\gamma)^{1/p}\xi(w),\qquad
 (B_i\zeta)(w)=\sum_{\gamma\in G^{a(w)}}m_i(\gamma)^{1/q}\zeta(w,\gamma).
\]
Their bounds follow from the subprobability condition and H\"older's inequality. Define the amplified operator by
\[
 (S_f\zeta)(w,\gamma)=\sum_{g\in G^{a(w)}}
 c(g,w)(f(g))J(g,w)^{1/p}\zeta(g^{-1}w,g^{-1}\gamma).
\]
The coordinate change $(w,\gamma)\mapsto(\gamma^{-1}w,\gamma)$, with the line identification and Radon--Nikodym weight, gives an onto isometry from $E$ to the space of $p$-integrable fields over $v\in W$ with fibres $\ell^p(G_{a(v)},L)$:
\[
 (\mathcal U\zeta)(v,\gamma)=J(\gamma,\gamma v)^{-1/p}
 c(\gamma,\gamma v)^{-1}\big(\zeta(\gamma v,\gamma)\big).
\]
The base measure is $\mu$. The isometry follows from \eqref{eq:changevar} with $\Phi(\gamma,w)=J(\gamma,w)^{-1}|\zeta(w,\gamma)|^p$. The inverse is
\[
 (\mathcal U^{-1}\eta)(w,\gamma)=J(\gamma,w)^{1/p}
 c(\gamma,w)\bigl(\eta(\gamma^{-1}w,\gamma)\bigr).
\]
To compute the conjugated operator, set $w=\gamma v$ and take $g\in G^{r(\gamma)}$. The multiplicativity identity for $c$ gives
\[
 c(g,w)(f(g))c(g^{-1}\gamma,g^{-1}w)\bigl(\eta(v,g^{-1}\gamma)\bigr)=c(\gamma,w)\bigl(f(g)\eta(v,g^{-1}\gamma)\bigr).
\]
The Radon--Nikodym factors cancel by the cocycle identity,
\[
 J(\gamma,w)^{-1/p}J(g,w)^{1/p}J(g^{-1}\gamma,g^{-1}w)^{1/p}=1.
\]
Substituting in the conjugated operator therefore gives
\[
 (\mathcal U S_f\mathcal U^{-1}\eta)(v,\gamma)
 =\sum_{g\in G^{r(\gamma)}} f(g)\eta(v,g^{-1}\gamma),
\]
which is the scalar regular representation $\lambda_{a(v)}^p(f)$ on $\ell^p(G_{a(v)},L)$. Hence $\|S_f\|\leq\|f\|_{F_\lambda^p(G,L)}$. On the other hand, substitution shows that $B_iS_fA_i=T_p(k_if)$. It follows that
\[
 \|T_p(f)\|=\lim_i\|T_p(k_if)\|\leq\|f\|_{F_\lambda^p(G,L)}.
\]
The norming spatial representation result for $p\ne2$ in Lemma~\ref{lem:spatial} gives the assertion.
\end{proof}

\section{Gaussian realizations and full coefficient completions}\label{sec:full}
For the full comparison in the a-T-menable case, we use Gaussian realizations of measurable unitary representations.

\subsection{Gaussian realization on a fixed Hilbert space}
The classical Gaussian construction realizes unitary representations on scalar $L^p$-spaces; see \cite[Lemma 2.3 and Remark 2.4]{NP} and its application to group algebra norms in \cite[proof of Theorem 3.3]{Elk}. For circle twists we need a refinement: the ordinary Gaussian composition operator for a central scalar $\lambda$ sends $F(z)$ to $F(\lambda z)$, which does not act by $\lambda$ on the whole space (consider constant functions). We separate the common circle rotation from the transformation by passing to a quotient probability space. Choosing a representative of each orbit with positive first coordinate (outside a null set), we decompose the Gaussian transformation as $R_Uz=\beta_U(z)\varphi_U(z)$. Here $\varphi_U$ acts on the quotient and $\beta_U$ records the discarded phase. The goal is to obtain isometries
\[
 (S_U F)(z)=\beta_U(z)F(\varphi_U(z)),\qquad
 S_{UV}=S_US_V,\quad S_{\lambda U}=\lambda S_U.
\]
The following lemma gives the identities needed for this construction.

\begin{lemma}[Gaussian circle quotient]\label{lem:gaussianquotient}
Put $H=\ell^2(\N)$ and equip its unitary group with the Borel $\sigma$-algebra generated by the matrix-entry functions $U\mapsto U_{ij}$, equivalently the Borel $\sigma$-algebra of the strong operator topology. There are a standard Borel probability space $(Z_0,\nu_0)$, linear isometries $j_p^0:H\to L^p(Z_0,\nu_0)$ for $1\leq p<\infty$, and jointly Borel maps $(U,z)\mapsto\varphi_U(z)\in Z_0$ and $(U,z)\mapsto\beta_U(z)\in\T$ such that each $\varphi_U$ preserves $\nu_0$ and, for fixed unitaries $U,V$, $\lambda\in\T$ and $v\in H$,
\begin{align*}
 \varphi_{UV}&=\varphi_V\circ\varphi_U,&
 \beta_{UV}&=\beta_U(\beta_V\circ\varphi_U),\\
 \varphi_{\lambda U}&=\varphi_U,&\beta_{\lambda U}&=\lambda\beta_U,\\
 j_p^0(Uv)&=\beta_U(j_p^0(v)\circ\varphi_U).
\end{align*}
The identities hold modulo null sets, with $\varphi_I=\id$ and $\beta_I=1$. In particular, $\varphi_{U^*}$ is inverse to $\varphi_U$ modulo null sets. The maps $\varphi_U,\beta_U$ are independent of $p$, and $j_p^0(v)(z)$ has a jointly Borel representative in $(v,z)$.
\end{lemma}
\begin{proof}
Let $Z=\C^{\N}$ with the product probability $\nu$ of independent standard circular complex Gaussians $z_i$, each with density $\pi^{-1}e^{-|z|^2}$ (rotation-invariant law, mean zero and variance one). Put
\[
 j_p(v)(z)=c_p^{-1}\sum_i v_i z_i,\qquad c_p=(\mathbb E|z_1|^p)^{1/p}.
\]
A finite sum $\sum_i v_i z_i$ has the law of $\|v\|_2 z_1$, by unitary invariance of the finite-dimensional Gaussian density. Hence the partial sums defining $j_p$ are Cauchy in $L^p$ and the map is a complex linear isometry. The unnormalized sums are an $L^2$-bounded martingale and converge almost surely to the same limit. The exceptional set can depend on $v$.

For a unitary $U$ on $H$, define $(R_Uz)_i=\sum_j U_{ji}z_j$ on the common convergence set of the countably many coordinate series. For $a=(a_1,\ldots,a_n,0,\ldots)\in H$, we have
\[
 \sum_{k=1}^n a_k(R_Uz)_k=\sum_j(Ua)_jz_j.
\]
By the preceding Gaussian distribution identity, extended to square-summable coefficients by $L^2$-convergence, and $\|Ua\|_2=\|a\|_2$, this has the same law as $\sum_{k=1}^n a_kz_k$. Taking real parts gives equality of the characteristic functions on $\mathbb R^{2n}$, since every real linear functional on $\C^n$ is the real part of a complex linear functional. Hence the first $n$ coordinates of $R_Uz$ have the same joint distribution as those of $z$ for every $n$. Consequently $R_U$ preserves $\nu$, and
\begin{equation}\label{eq:gauss}
 j_p(Uv)=j_p(v)\circ R_U,\qquad R_{UV}=R_V\circ R_U,\qquad R_{\lambda U}=\lambda R_U.
\end{equation}
The first identity holds on finitely supported vectors by the coordinate formula, then for all vectors by $L^p$-continuity. The second follows by applying the first twice to each coordinate function, using preservation of $\nu$ to compose almost-everywhere identities. The third follows by homogeneity of the series. In particular $R_{U^*}$ is inverse to $R_U$ modulo null sets. The sets on which the coordinate series converge and these identities hold are invariant under simultaneous circle rotation (on the domains of the series).

Take the cross-section $Z_0=\{z:z_1\in(0,\infty)\}$ for simultaneous circle rotation on $\{z_1\ne0\}$, with probability $\nu_0=Q_*\nu$, where
\[
 \rho(z)=z_1/|z_1|,\qquad Q(z)=\overline{\rho(z)}z\qquad(z_1\ne0).
\]
Define $j_p^0(v)(z)=c_p^{-1}\sum_i v_i z_i$ on $Z_0$. Homogeneity of the series gives
\[
 j_p(v)(z)=\rho(z)j_p^0(v)(Q(z))
\]
almost everywhere. As $|\rho|=1$ and $\nu_0=Q_*\nu$, this proves that $j_p^0$ is an isometry; linearity follows from the series. In particular, any rotation-invariant $\nu$-conull set has $\nu_0$-conull intersection with $Z_0$. For $z\in Z_0$ write
\[
 R_Uz=\beta_U(z)\varphi_U(z),\qquad
 \beta_U(z)=\rho(R_Uz),\quad \varphi_U(z)=Q(R_Uz).
\]
The defining convergence and nonvanishing conditions hold $\nu_0$-almost everywhere by rotation invariance and preservation of $\nu$. Homogeneity gives $QR_UQ=QR_U$ almost everywhere, so $(\varphi_U)_*\nu_0=(QR_UQ)_*\nu=Q_*\nu=\nu_0$.

For fixed $U,V$, the rotation-invariant conull set on which the required series converge, the first coordinates used in the decompositions are nonzero and the composition identity holds has $\nu_0$-conull intersection with $Z_0$. There,
\[
 R_{UV}z=\beta_U(z)\beta_V(\varphi_U(z))\varphi_V(\varphi_U(z)).
\]
Uniqueness of the decomposition into a circle factor and a vector in $Z_0$ gives the asserted composition identities. The scalar identities follow from homogeneity, on the same convergence and nonvanishing set for all $\lambda\in\T$. For fixed $v$, the intertwining identity follows from \eqref{eq:gauss} and homogeneity of the series on a rotation-invariant conull set, since $R_Uz=\beta_U(z)\varphi_U(z)$ on $Z_0$.

Finally, all finite coordinate sums are jointly Borel in $(U,z)$. The convergence and nonvanishing sets and the limits are Borel. Extend $\varphi_U$ and $\beta_U$ to the exceptional set by a fixed vector in $Z_0$ and the phase $1$, respectively, to obtain jointly Borel maps. The same argument for the partial sums of $j_p^0(v)$, with value zero on the divergence set, gives its jointly Borel representative.
\end{proof}

\subsection{Measurable groupoid realization}
\begin{lemma}[Gaussian realization]\label{lem:gaussian}
Let $(W,a,\mu)$ be a measured action of $G$. Suppose a measurable field of separable Hilbert spaces $(H_w)_{w\in W}$ carries a measurable unitary representation $U(l,w):H_{g^{-1}w}\to H_w$ of the pullback twist for norm-one $l\in L_g$ and $a(w)=r(g)$, satisfying
\[
 U(\lambda l,w)=\lambda U(l,w),\qquad
 U(lm,w)=U(l,w)U(m,g^{-1}w).
\]
After restricting $W$ to the invariant set of nonzero Hilbert fibres, there is a measured action on a Borel subset $\widetilde W\subseteq W\times Z_0$ (with $Z_0$ as in Lemma~\ref{lem:gaussianquotient}), with a phase for $L$, such that the projection onto $W$ is equivariant and each fibre has full $\nu_0$-measure. With $\widetilde\mu=(\mu\times\nu_0)|_{\widetilde W}$, the Radon--Nikodym derivatives are pulled back from $W$. For every $1\leq p<\infty$, fibrewise linear isometries induce an isometric embedding of the space $L^p(W;H_w)$ of measurable sections into $L^p(\widetilde W,\widetilde\mu)$, intertwining the integrated Hilbert-field and scalar spatial representations. The enlarged action and phase are independent of $p$.
\end{lemma}
\begin{proof}
\emph{Measurable identification of the Hilbert fibres.} Discard the invariant measurable subset of zero Hilbert fibres and replace $H_w$ by $\widehat H_w=H_w\otimes_2\ell^2(\N)$, with representation $U(l,w)\otimes 1$. The original field embeds equivariantly by $v\mapsto v\otimes e_1$. All amplified fibres are now infinite-dimensional and separable. Applying Gram--Schmidt to a fundamental sequence of the amplified field, choosing the first nonzero residual at each step, gives a measurable orthonormal basis: the residual norms are measurable and the first-index choices partition the base into countably many measurable sets. The resulting coordinate isomorphisms identify all amplified fibres with $\ell^2(\N)$, and the transported operators have measurable matrix entries. We henceforth use these coordinates and write $U_l=U(l,w)$ for the transported unitary.

\emph{Fibrewise Gaussian transformations.} For $a(w)=r(g)$ and norm-one $l\in L_g$, Lemma~\ref{lem:gaussianquotient} gives
\[
 \varphi_g(w,z)=\varphi_{U_l}(z),\qquad \beta_l(w,z)=\beta_{U_l}(z).
\]
The first map is independent of the frame modulo null sets. The candidate inverse action is $(w,z)\mapsto(g^{-1}w,\varphi_g(w,z))$. For composable $g,h$ and unit vectors $l\in L_g$, $m\in L_h$, the lemma and multiplicativity of the transported operators give
\begin{align*}
 \varphi_{gh}(w,z)&=\varphi_h(g^{-1}w,\varphi_g(w,z)),\\
 \beta_{\lambda l}(w,z)&=\lambda\beta_l(w,z),\\
 \beta_{lm}(w,z)&=\beta_l(w,z)\beta_m(g^{-1}w,\varphi_g(w,z)),\\
 j_p^0(U(l,w)v)(z)&=\beta_l(w,z)j_p^0(v)(\varphi_g(w,z)).
\end{align*}
For each admissible base point these identities hold $\nu_0$-almost everywhere (for each fixed vector in the intertwining identity); on the coordinate convergence and nonvanishing sets the scalar identities hold for all circle multiples of a chosen frame.

\emph{Passage to a Borel action.} Choose a norm-one section on each bisection $U\in\mathcal U$, agreeing with the canonical identity section on every idempotent bisection. In these frames the jointly Borel maps from Lemma~\ref{lem:gaussianquotient} define preliminary inverse transformations on $W_U^r\times Z_0$. Each preliminary transformation preserves the probability measure from its source fibre to its target fibre. Impose the unit, inverse, product and restriction identities for the countably many frames, including their phase relations and the coordinate convergence and nonvanishing conditions. The union $N$ of the resulting exceptional Borel sets is fibrewise null. Deleting $N$ alone need not leave an invariant set: we must also delete points that can enter $N$ under finite compositions. Let $\mathcal F$ consist of all finite compositions of the preliminary transformations on their natural domains, including the identity. Then
\[
 N^\sharp=\bigcup_{F\in\mathcal F}F^{-1}(N)
\]
is Borel and fibrewise null by probability preservation, hence null by Fubini. If a preliminary transformation sends a point into $N^\sharp$, a further finite composition sends its image into $N$, so the original point already belongs to $N^\sharp$. Thus $\widetilde W=(W\times Z_0)\setminus N^\sharp$ is preserved by all preliminary transformations on their domains and has full probability fibres. The imposed identities give inverse bijections on these domains and ensure that the transformations glue to a Borel action with anchor $a(w)$, and that $c(g,(w,z))(l)=\beta_l(w,z)$ defines a phase by linear extension. The projection onto $W$ is equivariant.

\emph{Intertwining the integrated representations.} In the amplified coordinates, the global embedding is $\mathcal J_p\xi(w,z)=j_p^0(\xi(w))(z)$ on the surviving set, jointly measurable by the lemma. Fibrewise isometry and integration give
\[
 \|\mathcal J_p\xi\|_p^p=\int_W\int_{Z_0}|j_p^0(\xi(w))(z)|^p\,d\nu_0(z)\,d\mu(w)
 =\int_W\|\xi(w)\|^p\,d\mu(w).
\]
The inverse bisection transformation sends $(w,z)$ to $(b_U^{-1}(w),\varphi_g(w,z))$, where $g\in U$ and $r(g)=a(w)$. The second coordinate preserves $\nu_0$ between these fibres, so changing variables first in the fibre and then in the base gives the enlarged derivative $J_U(w)$ and nonsingularity. Write $T_p^H(f)$ for the integrated Hilbert-field operator given by the formula preceding \eqref{eq:schur} with $A(g,w)=U(f(g),w)$ (extended linearly in the line variable), and $\widetilde T_p(f)$ for the scalar operator \eqref{eq:scalarspatial} on the enlargement. The fibrewise intertwining identity, the unchanged derivative and the finite bisection cover of $\supp f$ give, by Fubini,
\[
 \widetilde T_p(f)\mathcal J_p=\mathcal J_p T_p^H(f)\qquad(f\in C_c(G,L)).
\]
Composing with the equivariant embedding into the amplified field proves the assertion.
\end{proof}

\begin{proof}[Proof of Lemma~\ref{lem:spatial} for $p=2$]
The norm of $F^2(G,L)$ is the full twisted $C^*$-norm \cite[Theorem 5.13(3)]{BKM}. Disintegrate a separable nondegenerate Hilbert representation by \cite[Theorem 4.13]{MW}. This supplies a quasi-invariant measure on the unit space, a measurable Hilbert field, and a fibrewise representation $\Pi_g:L_g\to\B(H_{s(g)},H_{r(g)})$. Restrict to the essential fibres $\Pi_x(1_x^L)H_x$, if necessary: the integrated operators vanish on the orthogonal complement by the unit identities. On these fibres, $\Pi_g(l)$ is unitary for norm-one $l$ since $l^*l=1_{s(g)}^L$ and $ll^*=1_{r(g)}^L$. By countability of the trivializing basis and quasi-invariance, the representation identities hold on a conull invariant restriction. For the canonical action on $W=G^{(0)}$, \eqref{eq:changevar} gives $J(g,r(g))=d\nu_s/d\nu_r(g)$, where $\nu_r,\nu_s$ are the measures obtained by integrating the range and source counting systems against $\mu$. Thus the modular weight $\Delta^{-1/2}$ of \cite[Proposition 4.10 and Remark 4.11]{MW} equals $J^{1/2}$. Lemma~\ref{lem:gaussian} with $p=2$ embeds this representation into a scalar spatial representation, yielding the desired bound. The reverse bound follows from \eqref{eq:schur}.
\end{proof}

\subsection{Full coefficient completions}
We now construct the auxiliary full norms and verify the comparison criterion of Theorem~\ref{thm:criterion}. The coefficient representations and their induction from full corners are the usual Hilbert-space constructions; the additional work is to verify measurability and covariance on the varying Hilbert fibres and boundedness on the resulting $L^p$-spaces.

For $1<p<\infty$, take a measured action $(W,a,\mu)$ as in Section~\ref{sec:spatial}, a measurable field of separable Hilbert spaces $H_w$, $*$-representations $\pi_w:D_{a(w)}\to\B(H_w)$, and a measurable unitary representation $U(l,w):H_{g^{-1}w}\to H_w$ of the pullback twist, as in Lemma~\ref{lem:gaussian}. Require the covariance identity
\[
 U(l,w)\pi_{g^{-1}w}(b)U(l,w)^*=\pi_w(\alpha_g(b))
\]
for $a(w)=r(g)$, norm-one $l\in L_g$ and $b\in D_{s(g)}$. Measurability of $\pi$ means that, for every $d\in D$ and measurable vector fields $\xi,\eta$, the function
\[
 w\longmapsto\langle \pi_w(d(a(w)))\xi(w),\eta(w)\rangle
\]
is measurable. It suffices to check this on a fundamental sequence. Degenerate coefficient representations are allowed.

Extend $U(\cdot,w)$ linearly on each line. For $f\in\cc(G,L;D)$ and $a(w)=r(g)$, define $A_f(g,w)$ as the image of $f(g)$ under the linear map induced by the bilinear assignment
\[
 L_g\times D_{r(g)}\longrightarrow\B(H_{g^{-1}w},H_w),
 \qquad (l,d)\longmapsto\pi_w(d)U(l,w).
\]
Since $L_g$ is one-dimensional and $\|\pi_w(d)U(l,w)\|\leq\|d\|\|l\|$, this map on $L_g\otimes_{\C}D_{r(g)}$ is contractive. Measurability of $A_f$ follows from the measurability of $\pi$ and $U$ and the spanning family of bisection sections described in Section~\ref{sec:mixed}. The integrated operator on $L^p(W;H_w)$ is
\begin{equation}\label{eq:mixed}
 (T(f)\xi)(w)=\sum_{g\in G^{a(w)}}J(g,w)^{1/p}A_f(g,w)\xi(g^{-1}w).
\end{equation}
For composable arrows $g,h$ and elementary tensors $l\otimes d$ and $m\otimes b$ in their respective fibres, covariance gives
\begin{align*}
 \pi_w(d)U(l,w)\pi_{g^{-1}w}(b)U(m,g^{-1}w)
 &=\pi_w(d\alpha_g(b))U(l,w)U(m,g^{-1}w)\\
 &=\pi_w(d\alpha_g(b))U(lm,w).
\end{align*}
This is the operator associated with the product $(l\otimes d)(m\otimes b)$. The Radon--Nikodym cocycle identity and regrouping the convolution sums as in Section~\ref{sec:spatial} now give $T(f)T(k)=T(f*k)$. The Hilbert-valued estimate preceding \eqref{eq:schur}, with $A=A_f$ and $k(g)=\|f(g)\|$, gives $\|T(f)\|\leq\|f\|_I$. Define $m_{\maxi,p}(f)$ to be the supremum of the norms of these integrated operators.

For $1<p<\infty$, the regular mixed representations $\Lambda_{x,\pi}^p$ are special cases of \eqref{eq:mixed}: take the countable set $W=G_x$ with counting measure, anchor $r$ and the left action. The bisection transformations preserve counting measure, so $J(g,\gamma)=1$. Use $H_\gamma=L_\gamma\otimes_2 H_\pi$, the coefficient representations $1\otimes(\pi\circ\alpha_\gamma^{-1})$, and $U(l,\gamma)(v\otimes\zeta)=lv\otimes\zeta$. Then $L^p(W;H_w)=E_{x,\pi}^p$, and the integrated formula is exactly that of $\Lambda_{x,\pi}^p$. Define $m_{\maxi,p}=m_{\red,p}$ for $p=1,\infty$; these auxiliary endpoint choices suffice because the scalar full and reduced norms coincide at the endpoints. For general coefficients we do not assert that the maximum of the two mixed endpoint norms is the $I$-norm. Thus for every $p$,
\begin{equation}\label{eq:fullbound}
 \sup_g\|f(g)\|\leq m_{\red,p}(f)\leq m_{\maxi,p}(f)\leq\|f\|_I.
\end{equation}
For nonempty $P\subseteq[1,\infty]$ put $m_{\maxi,P}=\sup_{p\in P}m_{\maxi,p}$ and denote the corresponding completion by $M_{\maxi,P}(D)$. We have canonical homomorphisms $A_I(D)\to M_{\maxi,P}(D)\to M_{\red,P}(D)$.

For an invariant ideal $J\triangleleft D$ (including $J=D$), the essential subspaces
\[
 H_w^J=\overline{\operatorname{span}}\pi_w(J_{a(w)})H_w
\]
form a measurable Hilbert subfield. Indeed, the orthogonal projections $P_w^J$ onto them are the strong limits of $\pi_w(u_n(a(w)))$ for a sequential positive contractive approximate identity $(u_n)$ of $J$. Their ranges have fundamental vectors $P_w^Jv_m(w)$, where $(v_m)$ is a fundamental sequence for the original field. By covariance and invariance of $J$, $U(l,w)$ maps $H_{g^{-1}w}^J$ onto $H_w^J$ for norm-one $l\in L_g$. For a section with coefficients in $J$, the integrated operator is the composition of the fibrewise orthogonal projection onto the essential field, the integrated operator of the restricted representation, and the inclusion of that field. Since the projection is contractive and the inclusion is isometric on the corresponding $L^p$-spaces, restriction preserves the operator norm.

\begin{lemma}\label{lem:scalar}
For $D=C_0(G^{(0)})$ with its canonical action, $M_{\maxi,P}(D)=F^P(G,L)$ isometrically.
\end{lemma}
\begin{proof}
Fix $1<p<\infty$. By the essential-field observation with $J=D$, it suffices to consider nondegenerate coefficient representations. For $D=C_0(G^{(0)})$ these act by scalar multiplication on every fibre. Lemma~\ref{lem:gaussian} then embeds the mixed representation isometrically into a scalar spatial representation, so its norm is bounded by the full scalar norm. Conversely the scalar spatial representations occur by taking one-dimensional Hilbert fibres and $U(l,w)=c(g,w)(l)$. Lemma~\ref{lem:spatial} gives the reverse inequality.

At $p=1,\infty$ the result follows from Lemma~\ref{lem:scalarred} and the endpoint norm equalities. Take suprema over $P$.
\end{proof}

\begin{theorem}\label{thm:sc}
Suppose that $G$ is amenable or a-T-menable. For every separable $G$-$C^*$-algebra $D$ and every nonempty $P\subseteq[1,\infty]$, the homomorphisms
\[
 A_I(D)\longrightarrow M_{\maxi,P}(D)\longrightarrow M_{\red,P}(D)
\]
induce $K$-theory isomorphisms. In particular, the canonical homomorphisms
\[
 F_I(G,L)\longrightarrow F^P(G,L)\longrightarrow F_\lambda^P(G,L)
\]
induce $K$-theory isomorphisms.
\end{theorem}
\begin{proof}
We verify conditions (C1)--(C3) for $m_{\maxi,p}$ when $1<p<\infty$. At $p=1,\infty$ these conditions hold by the proof of Theorem~\ref{thm:reducedsc}, since the auxiliary norms are the corresponding regular norms. \par\emph{(C1): Functoriality and invariant ideals.} For an equivariant coefficient homomorphism $\varphi:D\to E$, write $\varphi_*$ for its induced map on sections. Keeping the measured action and twisted unitary representation fixed, equivariance gives
\[
 T_{\pi,U}(\varphi_*f)=T_{\pi\circ\varphi,U}(f),
 \qquad (\pi\circ\varphi)_w=\pi_w\circ\varphi_{a(w)}.
\]
Degenerate representations are allowed, so taking suprema gives contractivity for arbitrary equivariant $*$-homomorphisms.

For an invariant ideal $J\triangleleft D$, the essential-field observation gives one norm inequality by restriction to $H_w^J$. Conversely, after restricting an ideal representation to its essential field, choose a sequential positive contractive approximate identity $(u_n)$ of $J$. Then its nondegenerate fibre representations $\rho_w$ extend uniquely to the ambient fibres by
\[
 \widetilde\rho_w(d(a(w)))=
 \operatorname*{s-lim}_{n\to\infty}\rho_w((du_n)(a(w))),\qquad d\in D.
\]
Since $du_n\in J$, these limits are measurable, and uniqueness of the nondegenerate extension gives covariance. Thus ideal inclusions are isometric, proving (C1).

\emph{(C2): Multiplier operations.} For the multiplier operations, use the essential coefficient field $H_w^D$ defined in the same manner with $J=D$. If $m\in M(D)$, the multiplier extension on this field gives measurable operators $\widetilde\pi_w(m_{a(w)})$ of norm at most $\|m\|$: measurability follows from the strong limits of the images of $mu_n$ for a sequential contractive approximate identity $(u_n)$ of $D$. Extend these operators by zero on the orthogonal complement. Writing $M_m$ for multiplication by this operator field, we have
\[
 T(mf)=M_mT(f),\qquad T(fm)=T(f)M_m.
\]
The second identity uses covariance extended to multipliers on the essential fields. Since $\|M_m\|\leq\|m\|$, this proves (C2).

\emph{(C3): Full corners.} For an invariant full multiplier projection $e$, the multiplier extension just described gives a measurable projection field $\widetilde\pi_w(e_{a(w)})$, extended by zero on the orthogonal complements of $H_w^D$. By invariance of $e$ and covariance, its ranges form an invariant measurable subfield. Restricting to this subfield gives a corner representation. The integrated operators of corner sections vanish on the complementary field. In the converse direction, after restricting to the essential coefficient field as above, start with a nondegenerate corner representation $(\rho_w,U(l,w))$ on the field $(H_w)$ and induce the coefficient representations by left multiplication on the interior tensor products
\[
 K_w=D_{a(w)}e_{a(w)}\otimes_{\rho_w}H_w.
\]
Let $(d_n)$ be norm dense in $D$ and $(v_m)$ a fundamental sequence for $(H_w)$. Put $\zeta_{n,m}(w)=d_n(a(w))e_{a(w)}\otimes v_m(w)$. These tensors have dense span in $K_w$ and, with the inner product linear in the second variable,
\[
 \langle\zeta_{n,m}(w),\zeta_{k,j}(w)\rangle
 =\langle v_m(w),\rho_w((ed_n^*d_ke)(a(w)))v_j(w)\rangle.
\]
Since $ed_n^*d_ke\in eDe$, the Gram matrices are measurable, and this defines a measurable Hilbert field $(K_w)$. Measurability of the induced coefficient representations follows by the same calculation with $d_n^*d_k$ replaced by $d_n^*dd_k$ for $d\in D$.

For $a(w)=r(g)$ and norm-one $l\in L_g$, the induced twisted representation $\widetilde U(l,w)$ is
\[
 de_{s(g)}\otimes v\longmapsto\alpha_g(d)e_{r(g)}\otimes U(l,w)v,
 \qquad d\in D_{s(g)},\quad v\in H_{g^{-1}w}.
\]
Invariance and covariance ensure that this map respects the balancing relations and preserves inner products; its inverse is obtained from $l^*$ and $g^{-1}$. Multiplicativity and the scalar circle identity follow from those for $U$. To see measurability, fix a trivializing bisection and a continuous norm-one section of $L$ on it. The transported coefficients $\alpha_g(d_n(s(g)))$ define continuous local coefficient sections via the range map; after local compactly supported cutoffs these extend to elements of $D$. Write $x=r(g)$, $y=s(g)$, $w'=g^{-1}w$ and $b_{kn}(g)=e_x d_k(x)^*\alpha_g(d_n(y))e_x$. The matrix coefficients of the induced action are
\[
 \langle\zeta_{k,j}(w),\widetilde U(l,w)\zeta_{n,m}(w')\rangle
 =\langle v_j(w),\rho_w(b_{kn}(g))U(l,w)v_m(w')\rangle.
\]
They are therefore measurable by the original measurability assumptions. On the range of the induced projection $e_{a(w)}$, the fibrewise map
\[
 (e_{a(w)}D_{a(w)}e_{a(w)})\otimes_{\rho_w}H_w
 \longrightarrow H_w,\qquad b\otimes v\longmapsto\rho_w(b)v
\]
is unitary by the same inner product and nondegeneracy argument as in Theorem~\ref{thm:reducedsc}. These maps are measurable on the projected fundamental tensors and intertwine the corner coefficient representations and the twisted action by covariance: the image of $\alpha_g(b)\otimes U(l,w)v$ is $U(l,w)\rho_{g^{-1}w}(b)v$. The Radon--Nikodym factors are unchanged. This gives the isometric equality of the corner norms, as required in (C3). All three conditions pass to the supremum over $P$. By \eqref{eq:fullbound}, Theorem~\ref{thm:criterion} shows that the first comparison homomorphism induces a $K$-theory isomorphism. The composite of the two comparison homomorphisms also induces a $K$-theory isomorphism by Theorem~\ref{thm:reducedsc}. Hence the second comparison homomorphism induces an isomorphism as well. The scalar assertion follows by taking $D=C_0(G^{(0)})$ with its canonical action and applying Lemmas~\ref{lem:scalarred} and~\ref{lem:scalar}.
\end{proof}

\section{Countable approximation and simultaneous norms}\label{sec:approx}
We remove the countability assumption using second-countable models. The reduced comparison and amenable norm equality pass directly to these models. For the full comparison in general we also need interpolation and a direct limit argument for the universal norms.

\begin{lemma}[Descent of twists]\label{lem:descent}
Suppose $G$ is $\sigma$-compact. Let $L$ be a locally trivial Fell line bundle over $G$. Given countably many sections in $C_c(G,L)$ and countably many continuous scalar-valued functions on $G$, there is a proper continuous surjective groupoid homomorphism $q:G\to G_0$ onto a second-countable locally compact Hausdorff \'etale groupoid, inducing bijections of source fibres, and a locally trivial Fell line bundle $L_0$ over $G_0$, such that $L\cong q^*L_0$. The prescribed sections are pullbacks of compactly supported sections of $L_0$, and the prescribed scalar functions factor continuously through $q$. If $G$ is amenable, $G_0$ may be chosen amenable. If a continuous locally proper negative-type function $\psi$ is among the prescribed functions, then the induced function $\psi_0$ on $G_0$ is again locally proper and of negative type.
\end{lemma}
\begin{proof}
We use Austin--Zhang's approximation theorem \cite[Propositions 5.14, 5.21, 5.22 and Lemma 5.23]{AZ}. It gives a proper continuous surjective fibrewise-bijective quotient as above through which any prescribed countable family of continuous scalar-valued functions on $G$ factors. Indeed, pull back the normal sequences of small-ball covers of their metric codomains and use the simultaneous refinement in Proposition 5.14, with Proposition 5.21 (or 5.22 for amenability). The induced functions are continuous because $q$ is a quotient map. To descend the line bundle, we encode its structure by scalar functions: norms determine the trivializing patches, inner products determine the transition functions, and pairings with products and adjoints determine the bundle operations.

By local triviality and $\sigma$-compactness, choose countably many $s_i\in C_c(G,L)$ supported in trivializing bisections, such that the open sets $O_i=\{g\in G:\|s_i(g)\|>0\}$ cover $G$. Form a countable family of sections containing these generators, the prescribed sections, the convolutions $s_i*s_j$ and the adjoints $s_i^*$. Enlarge the prescribed countable family of scalar-valued functions by including the norms and pairwise Hermitian inner products of all sections in this family, as well as their pairings with the canonical identity section on the clopen unit space (extended by zero). All are continuous scalar functions on $G$.

Since the norm functions of the $s_i$ descend, $q^{-1}(q(O_i))=O_i$, that is, each $O_i$ is saturated with respect to $q$. Their images $O_i^0=q(O_i)$ are open because $q$ is a quotient map. Moreover $O_i^0$ is a bisection: two arrows in it with a common source lift to arrows of $O_i$ at any fixed unit over that source, by source-fibre bijectivity and saturation. They must coincide, since $O_i$ is a bisection. The same argument applies to range fibres by inversion. On these open sets, glue trivial Hermitian lines using the descended inner products of the norm-one sections $s_i/\|s_i\|$. All transition identities hold by surjectivity of $q$. This gives a locally trivial Hermitian line bundle $L_0$ with $q^*L_0\cong L$. Every section in the chosen family descends by its pairings with the $s_i$; its support lies in the compact image of its original support.

Write $s_i^0$ and $t_{ij}^0$ for the descended sections of $s_i$ and $s_i*s_j$. For composable $g_0\in O_i^0$, $h_0\in O_j^0$, prescribe the bilinear multiplication by
\[
 s_i^0(g_0)s_j^0(h_0)=t_{ij}^0(g_0h_0).
\]
Indeed, choose a lift $h$ of $h_0$. Since $q(r(h))=r(h_0)=s(g_0)$, source-fibre bijectivity gives a lift $g$ of $g_0$ with $s(g)=r(h)$. Thus $(g,h)$ is a composable lift of $(g_0,h_0)$. The lifts lie in $O_i,O_j$ by saturation; convolution of the two sections at their product consists of exactly one nonzero term, namely their fibre product. Thus this prescription agrees with the original multiplication after pullback. It is continuous in the local trivializations and compatible on overlaps. Similarly, the descended adjoint sections define the involution, and the identity pairings define the canonical identity section over the unit space. Every composable triple also lifts, so associativity and all other Fell line identities follow from those upstairs. The unit sphere bundle $\Sigma_0=\{l\in L_0:\|l\|=1\}$, with the inherited multiplication and involution, is a locally trivial circle twist over $G_0$, whose associated Fell line bundle is canonically isomorphic to $L_0$.

If a locally proper negative-type function $\psi$ factors through $q$, the negative-type inequality passes to the induced function $\psi_0$ by fibrewise bijectivity. Source-fibre injectivity gives $q^{-1}(G_0^{(0)})=G^{(0)}$, since the unique lift of a unit with source $x$ is $1_x$. If $K_0\subseteq G_0^{(0)}$ is compact, put $K=q^{-1}(K_0)$, a compact subset of $G^{(0)}$. Then for $R\geq0$,
\[
 \{g_0:r(g_0),s(g_0)\in K_0,\ \psi_0(g_0)\leq R\}
 =q(\{g:r(g),s(g)\in K,\ \psi(g)\leq R\}).
\]
The right-hand side is compact. This proves local properness.
\end{proof}

Pullback in Lemma~\ref{lem:descent} preserves $I$-norms and each reduced exponent norm exactly. It is an algebra homomorphism since the convolution sums correspond by fibrewise bijectivity. For reduced norms the bijection of source fibres and the isometries of line fibres intertwine the regular representations; for the $I$-norm use the source and range sums. For the full norms pullback is contractive by the universal property, but need not be isometric (for instance the pullback from a discrete free group to the groupoid of its amenable boundary action at $p=2$).

For a $\sigma$-compact groupoid, the images in $A=F_I(G,L)$ of the $I$-norm completions of all the second-countable models of Lemma~\ref{lem:descent} form a directed family of closed subalgebras. Indeed, given two models, choose countable dense collections of compactly supported sections of their $I$-norm completions (which are separable by second countability), pull them back and capture both collections in a new model. Its closed image contains both original images. The union contains $C_c(G,L)$. Under the hypotheses of Theorem~\ref{thm:main} we take amenable models in the amenable case, or require the specified locally proper negative-type function to factor through each quotient in the other case. Since pullback preserves each reduced exponent norm, it preserves the simultaneous reduced norm for every nonempty $P\subseteq[1,\infty]$. The images of the corresponding reduced completions are the closures of the images of these $I$-norm subalgebras under the canonical comparison homomorphism. They therefore also form a directed family with dense union.

For arbitrary $G$, every countable collection of compact supports is contained in a $\sigma$-compact open subgroupoid: cover the supports by countably many relatively compact $\sigma$-compact open bisections and generate an open subgroupoid. Its $\sigma$-compactness follows since inversion and finite composable products of the compact exhaustions give compact sets. Such subgroupoids form a directed family. Extension by zero preserves the $I$-norm and reduced norms: for the latter, decompose the regular source fibre into orbits for left multiplication by the subgroupoid, with the remaining coordinates contributing zero. For full norms, extension by zero is contractive by universality. If $G$ is amenable, we can use a cofinal family of amenable $\sigma$-compact open subgroupoids. Start with any $\sigma$-compact open subgroupoid $H_1$. Given $H_n$, choose an increasing compact exhaustion $(K_{n,j})_{j\geq1}$ whose interiors cover $H_n$. For each $j$, use amenability of $G$ to choose $m_{n,j}\in C_c(G,[0,1])$ satisfying the conditions in Section~\ref{sec:intro}, with normalization error at most $1/j$ on $r(K_{n,j})\cup s(K_{n,j})$ and invariance error at most $1/j$ on $K_{n,j}$. Adjoin the supports of these functions to $H_n$ and contain the resulting countable family of compact sets, including the exhaustion of $H_n$, in a $\sigma$-compact open subgroupoid $H_{n+1}$. Then $H=\bigcup_n H_n$ is $\sigma$-compact and open. Every compact subset of $H$ is contained in some $K_{n,j}$ for all sufficiently large $j$ at a fixed stage $n$. The functions $m_{n,j}$ are supported in $H$, so their fibre sums and invariance estimates are unchanged when restricted to $H$. This proves amenability of $H$. Starting with a subgroupoid containing the union of exhaustions of any two such subgroupoids also proves directedness of this cofinal family.

If $G$ has a continuous locally proper negative-type function $\psi$, use instead the open reductions $G|_U$ for $\sigma$-compact open subsets $U\subseteq G^{(0)}$. Every compact support lies in such a reduction, since its source and range images lie in a finite union of relatively compact $\sigma$-compact open neighbourhoods. These reductions are directed. If $U=\bigcup_n K_n$ for increasing compact $K_n\subset U$, then
\[
 G|_U=\bigcup_{n,m}\{g:r(g),s(g)\in K_n,\ \psi(g)\leq m\}.
\]
Each set is compact, so the reduction is $\sigma$-compact, and the restriction of $\psi$ is locally proper. Working with reductions ensures that these compact sublevel sets are unchanged.

\begin{proof}[Proof of Theorem~\ref{thm:main}: reduced comparison and amenable case]
For a $\sigma$-compact groupoid, the $I$-norm and the simultaneous reduced completions are the isometric directed limits of the corresponding completions of the second-countable models. Theorem~\ref{thm:reducedsc} and continuity of Banach algebra $K$-theory under contractive directed limits \cite[Theorem 6.4]{PhillipsCrossed} give the reduced comparison, with no restriction on $P$. Passing to the directed family of open subgroupoids or reductions gives the same conclusion for general $G$.

Suppose now that $G$ is amenable. Given a section $f\in C_c(G,L)$, first restrict to an amenable $\sigma$-compact open subgroupoid containing its support, and then choose a second-countable amenable model in which it descends to a section $f_0$. For each exponent $p$, isometry for the reduced norms, contractivity for the full norms, and Lemma~\ref{lem:amenable} give
\[
 \|f\|_{F_\lambda^p(G,L)}=\|f_0\|_{F_\lambda^p}=\|f_0\|_{F^p}
 \geq\|f\|_{F^p(G,L)}\geq\|f\|_{F_\lambda^p(G,L)}.
\]
Taking suprema over $P$ proves the isometric assertion and hence completes the $K$-theory comparison in the amenable case.
\end{proof}

\subsection{Interpolation and full norm limits}
\begin{lemma}\label{lem:limit}
Let $A$ be a Banach algebra which is the closure of a directed union of closed Banach subalgebras $A_i$. For $1\leq p<\infty$, let $U_p(A)$ be the Hausdorff completion of $A$ with respect to the seminorm
\[
 \|a\|_{u,p}=\sup_\pi\|\pi(a)\|,
\]
where $\pi$ ranges over all contractive representations of $A$ on scalar $L^p$-spaces. Then the canonical homomorphism
\[
 \varinjlim_i U_p(A_i)\longrightarrow U_p(A)
\]
is an isometric isomorphism. The connecting maps need not be isometric.
\end{lemma}
\begin{proof}
Each $U_p(A_i)$ is an $L^p$-operator algebra by taking a direct sum of norming representations. Put $B=\varinjlim_i U_p(A_i)$; by \cite[Theorem 6.2]{PVAF}, $B$ is an $L^p$-operator algebra. The compatible contractive homomorphisms $A_i\to U_p(A_i)\to B$ extend to a contractive homomorphism $A\to B$, which by the universal property induces a contraction $U_p(A)\to B$. Conversely, restriction of representations gives compatible contractive homomorphisms $U_p(A_i)\to U_p(A)$, hence a contractive homomorphism $B\to U_p(A)$. The two maps are inverse on the dense images of $\bigcup_i A_i$ and hence are mutually inverse isometric isomorphisms.
\end{proof}

By \cite[Theorem 5.13(4)]{BKM}, the universal completion $U_p(F_I(G,L))$ is canonically isometrically isomorphic to $F^p(G,L)$ for $1\leq p<\infty$. Thus Lemma~\ref{lem:limit} applies to the directed systems of groupoid algebras considered above.

\begin{proposition}\label{prop:convex}
For every locally compact Hausdorff \'etale groupoid $G$ and locally trivial Fell line bundle $L$, and every nonzero $f\in C_c(G,L)$, the functions
\[
 s\mapsto\log\|f\|_{F^{1/s}(G,L)},\qquad
 s\mapsto\log\|f\|_{F_\lambda^{1/s}(G,L)}
\]
are convex and continuous on $[0,1]$, where $1/0=\infty$. In particular, for nonempty $P\subseteq[1,\infty]$ and $a=\inf P$, $b=\sup P$, we have
\begin{align*}
 \|f\|_{F^P(G,L)}&=\max\{\|f\|_{F^a(G,L)},\|f\|_{F^b(G,L)}\},\\
 \|f\|_{F_\lambda^P(G,L)}&=\max\{\|f\|_{F_\lambda^a(G,L)},\|f\|_{F_\lambda^b(G,L)}\}.
\end{align*}
\end{proposition}
\begin{proof}
For reduced norms, convexity follows from Riesz--Thorin interpolation on the regular fibres for arbitrary $G$.

\emph{Full norms in the second-countable case.} The Radon--Nikodym weights in the spatial representations depend on $p$, so direct interpolation of these formulas is not immediate. We first reduce to measure-preserving actions using the Maharam extension (cf.~\cite{Maharam} and \cite[Section 2]{MdS}; for interpolation of group pseudofunction norms see \cite[Section 3]{Elk}). Fix a measured action and phase as in Lemma~\ref{lem:spatial}. On $\widetilde W=W\times(0,\infty)$ use the action
\[
 g(v,u)=(gv,J(g,gv)u)
\]
and the pullback phase. The cocycle identity makes this an action. It preserves $d\mu\,du$: on a bisection, changing variables $w=gv$ contributes $J(g,w)$ to the pushforward of $d\mu$, and changing variables from $u$ to $J(g,w)u$ contributes $J(g,w)^{-1}$ to the pushforward of $du$. Thus the integrated operator on $\widetilde W$ is
\[
 (S(f)F)(w,u)=\sum_{g\in G^{a(w)}}c(g,w)(f(g))F(g^{-1}w,u/J(g,w)).
\]
This single formula acts consistently at every exponent: the only weights are the section coefficients and phases, with no Radon--Nikodym power.

For $1<p<\infty$, the isometry $F(w,u)\mapsto e^{t/p}F(w,e^t)$ identifies $L^p(\widetilde W,d\mu\,du)$ with $L^p(W\times\mathbb R,d\mu\,dt)$. Under this isometry, $S(f)$ becomes the operator
\[
 (\widetilde T_p(f)\zeta)(w,t)=\sum_{g\in G^{a(w)}}
 c(g,w)(f(g))J(g,w)^{1/p}\zeta(g^{-1}w,t-\log J(g,w)).
\]
To recover the original representation norm, we use unit vectors on the logarithmic coordinate that become invariant under each fixed translation. Set $h_n=(2n)^{-1/p}\mathbf 1_{[-n,n]}$ and $V_n\xi=\xi\otimes h_n$. For every $a\in\mathbb R$,
\[
 \|h_n(\cdot-a)-h_n\|_p^p
 =\frac{|([-n,n]+a)\mathbin{\triangle}[-n,n]|}{2n}\longrightarrow0,
 \qquad \|h_n(\cdot-a)-h_n\|_p^p\leq2.
\]
Here $|\cdot|$ denotes Lebesgue measure. Suppose $f$ is supported in a bisection $U$. For $w\in W_U^r$, let $g$ be the unique arrow in $U$ with $r(g)=a(w)$, and put $E_n=\widetilde T_p(f)V_n\xi-V_nT_p(f)\xi$. Then
\begin{align*}
 \int_{\mathbb R}|E_n(w,t)|^p\,dt
 &=\|f(g)\|^pJ(g,w)|\xi(g^{-1}w)|^p
 \|h_n(\cdot-\log J(g,w))-h_n\|_p^p\\
 &\leq 2\|f\|_\infty^p J(g,w)|\xi(g^{-1}w)|^p.
\end{align*}
The bound is integrable by \eqref{eq:changevar} on $U$, and the integral on the left tends to zero for almost every $w$. Dominated convergence and a finite bisection decomposition give
\[
 \|\widetilde T_p(f)V_n\xi-V_nT_p(f)\xi\|_p\longrightarrow0.
\]
Since $V_n$ is an isometry, $\|T_p(f)\|\leq\|S(f)\|_{p\to p}$. By Lemma~\ref{lem:spatial}, the measure-preserving spatial models therefore norm the full algebra at every interior exponent. They also norm the two endpoints, since the source-fibre counting actions are measure preserving and give the regular representations (choose unit vectors in the line fibres), and the regular and full endpoint norms agree. Apply Riesz--Thorin to each fixed measure-preserving model, which acts by the same formula on all exponents, and take the supremum. This proves convexity of the full profile.

\emph{Passage to arbitrary groupoids.} For a $\sigma$-compact groupoid, Lemma~\ref{lem:limit} applied to the directed family of second-countable models gives the full norm of a section at each finite exponent as the infimum of its stage full norms (over the tail of stages containing the section); at infinity the norms are isometric. The logarithmic convexity inequality passes to the limit because the norms at its three exponents converge along this same directed set. For a general groupoid use the directed family of $\sigma$-compact open subgroupoids and apply Lemma~\ref{lem:limit} again. This proves convexity of the full profile for arbitrary $G$.

\emph{Continuity and simultaneous norms.} Interior continuity follows from convexity. For endpoint continuity, cover $\supp f$ by $N\geq1$ bisections. Applying $\lambda_x^p(f)$ to the canonical unit vector supported at $x$ gives a vector of norm $(\sum_{g\in G_x}\|f(g)\|^p)^{1/p}$. Composing $\lambda_x^p(f)$ with the coordinate projection onto $L_x\cong\C$ gives a functional of norm $(\sum_{g\in G^x}\|f(g)\|^{p'})^{1/p'}$, where $1/p+1/p'=1$ and $1<p<\infty$. Both norms are bounded by $\|\lambda_x^p(f)\|$. Each has at most $N$ nonzero entries. By H\"older's inequality and \cite[Theorem 5.13(2)]{BKM}, for $1<p<\infty$,
\begin{equation}\label{eq:endpoint}
 \max\{N^{-1/p'}I_s(f),N^{-1/p}I_r(f)\}
 \leq\|f\|_{F_\lambda^p}\leq\|f\|_{F^p}
 \leq I_s(f)^{1/p}I_r(f)^{1/p'}.
\end{equation}
Together with the endpoint norm identities, this gives continuity at both endpoints. The final assertion follows from continuity and convexity on the closed interval with endpoints $1/b,1/a$.
\end{proof}

Lemma~\ref{lem:limit} also gives continuity under contractive directed limits for universal norms defined by taking the maximum over finitely many finite exponents. Indeed, for an element $a$ of a fixed stage, one has
\[
 \inf_i\max_{p\in P}\nu_{i,p}(a)=\max_{p\in P}\inf_i\nu_{i,p}(a)
\]
for finite nonempty $P$, where $i$ ranges over the tail of stages containing $a$ and $\nu_{i,p}$ are the decreasing stage seminorms. In the groupoid setting, an additional exponent $\infty$ can be included because its full and reduced norms coincide and are preserved by the pullback and extension maps.

\begin{proof}[Completion of the proof of Theorem~\ref{thm:main}]
It remains to treat the full comparison when $G$ admits a continuous locally proper negative-type function. By Proposition~\ref{prop:convex}, it suffices to treat the two extremal exponents of $P$. First suppose $G$ is $\sigma$-compact. Use the directed family of models capturing the negative-type function. Theorem~\ref{thm:sc} gives the full comparison for each model, and Lemma~\ref{lem:limit} and its finite-family consequence give the full completion of $G$ as a contractive directed limit. All maps commute with the comparison arrows, so continuity of $K$-theory \cite[Theorem 6.4]{PhillipsCrossed} gives the full comparison. For general $G$, use the directed family of $\sigma$-compact open reductions described above and the same limit argument. Since the comparison from $F_I(G,L)$ to the reduced completion also induces a $K$-theory isomorphism, the full-to-reduced map induces one as well.
\end{proof}

\section{Applications}
\subsection{Groups and actions}
\begin{corollary}\label{cor:group}
Let $\Gamma$ be a discrete group which is amenable or admits a proper function of negative type, and let $\sigma$ be a normalized circle-valued group cocycle. For every nonempty $P\subseteq[1,\infty]$,
\[
 \ell^1(\Gamma,\sigma)\longrightarrow F^P(\Gamma,\sigma)\longrightarrow F_\lambda^P(\Gamma,\sigma)
\]
induces isomorphisms in $K$-theory. In particular, the canonical full-to-reduced map is a $K$-theory isomorphism for every countable discrete Haagerup group and every exponent.
\end{corollary}
\begin{proof}
View $\Gamma$ as a one-unit groupoid. Its $I$-norm is the ordinary $\ell^1$ norm, and its cocycle twist and regular representations are the group ones. For a one-unit groupoid, local properness of a negative-type function is precisely properness. For countable discrete groups, the existence of such a function is equivalent to the Haagerup property \cite[Theorem 2.1.1]{CCJJV}. The result follows from Theorem~\ref{thm:main}.
\end{proof}

For $p=2$, the full-to-reduced conclusion recovers the usual $K$-theoretic consequence of $K$-amenability. For example, let $\mathbb F_n$ be the free group on $2\leq n<\infty$ generators and consider the trivial twist. Since $\mathbb F_n$ has the Haagerup property, Corollary~\ref{cor:group} identifies the $K$-groups of $F^P(\mathbb F_n)$ and $F_\lambda^P(\mathbb F_n)$ with those of $C_r^*(\mathbb F_n)$ through the common $\ell^1$ completion, for every nonempty exponent set $P$. The computation of Pimsner--Voiculescu \cite{PV} therefore gives
\[
 K_0(F^P(\mathbb F_n))\cong K_0(F_\lambda^P(\mathbb F_n))\cong\mathbb Z
\]
and
\[
 K_1(F^P(\mathbb F_n))\cong K_1(F_\lambda^P(\mathbb F_n))\cong\mathbb Z^n.
\]
Independence of the exponent for the individual reduced completions also follows from \cite[Theorem 1.5]{LY}, since $\mathbb F_n$ is hyperbolic.

\begin{corollary}\label{cor:action}
Let a countable discrete group $\Gamma$ act on a locally compact Hausdorff space $Y$ such that $\Gamma\ltimes Y$ satisfies the hypotheses of Theorem~\ref{thm:main}. For every $p\in[1,\infty]$, the $K$-groups of the full and reduced $L^p$-operator crossed products of $C_0(Y)$ by $\Gamma$ are canonically identified through $F_I(\Gamma\ltimes Y)$. The analogous statement holds for twisted crossed products associated to continuous normalized circle-valued $2$-cocycles on $\Gamma\ltimes Y$, and for simultaneous exponent completions.
\end{corollary}
\begin{proof}
Identify the crossed products with the groupoid completions using the covariance and integrated representation correspondence \cite[Example 4.8, Proposition 4.23, Theorem 5.13 and Remark 5.7]{BKM}; see also \cite{BK}. For finite $p$, the regular representation induced by the diagonal representation of $C_0(Y)$ on $\ell^p(Y)$ decomposes into the source-fibre regular representations. At infinity, use the absolute row sum norm, which agrees with the norm of the regular representation on $c_0(\Gamma\times Y)$; see \cite[Proposition 3.1 and Corollary 4.14]{BK}. Apply Theorem~\ref{thm:main}.
\end{proof}

For second-countable $Y$, the common comparison algebra can also be taken to be the usual $\ell^1$ crossed product. For a separable $G$-$C^*$-algebra $D$, where $G=\Gamma\ltimes Y$, write $A_S(D)$ for the section completion in the stronger norm
\[
 S(f)=\sum_{\gamma\in\Gamma}\sup_{y\in Y}\|f(\gamma,y)\|.
\]
In general $\|f\|_I\leq S(f)$ (cf. \cite[Example 4.8]{BKM}). Apply the proof of Theorem~\ref{thm:criterion} to the comparison arrow $K_*(A_S(D))\to K_*(A_I(D))$. The norm $S$ satisfies conditions (C1)--(C3) of Section~\ref{sec:kk} slice by slice. The proof of Proposition~\ref{prop:functor} works for $A_S(D)$: bisectionwise approximation on finitely many group slices gives homotopy invariance, corner fullness and convergence of the coefficient approximate identity in $S$, and the unit-supported norm is the coefficient norm. Hence the arrow functor factors through $KK^G$. For proper $D$, the compact set $C_K$ in Lemma~\ref{lem:proper} projects onto a finite set $E\subseteq\Gamma$, so on the corresponding cutoff subalgebra
\[
 \|f\|_I\leq S(f)\leq |E|\sup_{(\gamma,y)}\|f(\gamma,y)\|\leq |E|\|f\|_I.
\]
The same directed cutoff exhaustion is dense for $S$ by slice-wise approximation. Thus the comparison is an isomorphism on $K$-theory for proper coefficients and, by Tu's equivalence as in Theorem~\ref{thm:criterion}, for every separable coefficient algebra. Taking the scalar coefficient algebra and composing with Theorem~\ref{thm:main} proves the assertion for the usual $\ell^1(\Gamma,C_0(Y))$, including continuous cocycle twists.

By the amenability theorem for groupoids of finite dynamical complexity \cite[Theorem A.9]{GWY}, the result applies in particular to actions of finite dynamical complexity on compact Hausdorff spaces. It establishes the exponent independence of the crossed-product $K$-groups anticipated after \cite[Question 6.1]{ChungDC}, without identifying the domains of the corresponding assembly maps.

\subsection{Uniform Roe algebras}
Let $X$ be a uniformly discrete bounded-geometry metric space with finite-valued metric (in particular, $X$ is countable, being a countable union of finite balls if nonempty). Write $\mathcal S_u(X)$ for the completion of the bounded finite-propagation matrix algebra in the Schur norm
\[
 \|a\|_{\mathrm{Sch}}=\max\left\{\sup_x\sum_y|a_{xy}|,\ \sup_y\sum_x|a_{xy}|\right\}.
\]
For $p\in[1,\infty]$, let $B_u^p(X)$ denote the operator-norm closure in $\B(\ell^p(X))$ of the bounded finite-propagation matrices, acting by matrix multiplication. At $p=1$ and $p=\infty$, the operator norms on these matrices are the supremum of the absolute column and row sums, respectively.
\begin{corollary}\label{cor:roe}
If $X$ coarsely embeds into Hilbert space, then for every $p\in[1,\infty]$ the canonical map
\[
 \mathcal S_u(X)\longrightarrow B_u^p(X)
\]
induces a $K$-theory isomorphism. The same holds for completions in arbitrary simultaneous uniform Roe exponent norms.
\end{corollary}
\begin{proof}
The coarse groupoid $G(X)$ of \cite{STY} has compact unit space $\beta X$ and admits a continuous proper function of negative type by the coarse embedding characterization in \cite[Theorem 5.4]{STY}. It is the union of the compact open closures of the controlled sets $E_R=\{(x,y):d(x,y)\leq R\}$, each covered by finitely many compact open bisections using bounded geometry. Restriction to $X\times X$ identifies $C_c(G(X))$ with the bounded finite-propagation matrices: bounded functions on $E_R$ extend to its Stone--\v{C}ech compactification, and any compact subset of $G(X)$ is contained in a closure of some $E_R$. The $I$-norm restricts to the Schur norm by continuity of the finite fibre sums and density of $X$ in $\beta X$.

The canonical identification $F_\lambda^p(G(X))=B_u^p(X)$ is isometric for all $1\leq p\leq\infty$ by \cite[Proposition 4.1]{CD}. These identifications and $F_I(G(X))=\mathcal S_u(X)$ agree on the finite-propagation matrix algebra, so they also preserve the suprema over $P$. Apply Theorem~\ref{thm:main}.
\end{proof}

In particular, spaces with finite decomposition complexity or property A satisfy the hypothesis.

By Nowak's results \cite{Nowak1,Nowak2}, the Hilbert-space hypothesis of Corollary~\ref{cor:roe} is equivalent to coarse embeddability into $\ell^q$ for some (equivalently, every) $q\in[1,2]$. In light of the $\ell^p$-coarse Baum--Connes theorem for mixed-norm Roe algebras \cite[Theorem 1.2]{WXYZ}, it is natural to ask whether the same canonical norm comparisons for uniform Roe algebras hold for spaces coarsely embeddable into $\ell^q$ with $q>2$.

\subsection{Symmetrized completions and homotopies of twists}
For conjugate exponents $p,q$, the completion in $\max(\|\cdot\|_{F^p},\|\cdot\|_{F^q})$ is the full symmetrized completion, and similarly for the reduced norms, by the isometric opposite-exponent involution (\cite[Theorem 5.13(7)]{BKM} for full norms and \cite[Proposition 5.1(2)]{BKM} for reduced norms). Proposition~\ref{prop:convex} shows that the canonical maps from these completions to the corresponding $p$-completion and $C^*$-completion are defined. Under the hypotheses of Theorem~\ref{thm:main}, all these maps induce $K$-theory isomorphisms, since the comparison maps from $F_I(G,L)$ to their domains and codomains induce isomorphisms.

\begin{corollary}\label{cor:homotopy}
Suppose $G$ satisfies the hypotheses of Theorem~\ref{thm:main}, and let $L$ be a locally trivial Fell line bundle over $G\times[0,1]$ arising from a twist. For every $t\in[0,1]$ and every nonempty $P\subseteq[1,\infty]$, the evaluation maps
\[
 F^P(G\times[0,1],L)\longrightarrow F^P(G,L_t),\qquad
 F_\lambda^P(G\times[0,1],L)\longrightarrow F_\lambda^P(G,L_t)
\]
induce $K$-theory isomorphisms, as does evaluation on the $I$-norm completions.
\end{corollary}
\begin{proof}
Suppose first that $G$ is second countable. Under the stated hypotheses, $G$ satisfies the Baum--Connes conjecture with coefficients by Tu's theorem \cite{Tu}. Hence \cite[Theorem 4.6]{BP} gives the $K$-theory isomorphism for evaluation on the reduced twisted $C^*$-algebras. Both groupoids satisfy the comparison hypotheses: amenability is preserved by the product with the unit groupoid $[0,1]$, and a locally proper negative-type function pulls back along the projection to $G$. Evaluation is contractive in the $I$-norm and reduced norms; for full norms it is contractive by universality and $I$-contractivity. Naturality of the comparison maps and Theorem~\ref{thm:main} transfer the conclusion first to the $I$-norm, then to every full and reduced simultaneous completion.

For $\sigma$-compact $G$, perform the construction of Lemma~\ref{lem:descent} on $G\times[0,1]$ using a quotient of the form $q\times\id_{[0,1]}$. For every continuous scalar function $F$ used to encode the twist and prescribed sections on $G\times[0,1]$, include all the functions $F(\cdot,r)$, $r\in\mathbb Q\cap[0,1]$, in the scalar data for $q$. If $q(g)=q(h)$, equality of $F(g,r)$ and $F(h,r)$ for rational $r$ implies equality for all $r\in[0,1]$ by continuity. Since $q\times\id_{[0,1]}$ is a proper surjection, hence a quotient map, the descended functions are continuous. This gives the required descent of the twist with the interval coordinate unchanged.

At a fixed time $t$, each compactly supported section of $L_t$ lifts to one of $L$. Indeed, cover its support by finitely many product neighbourhoods trivializing $L$ near the slice. Decompose the section using a partition of unity subordinate to the corresponding open sets in $G$. Extend each compactly supported local scalar coefficient constantly in time, multiply by a time cutoff supported in the corresponding interval and equal to one at $t$, and extend by zero outside the chart. The sum is a compactly supported lift. The same argument applies to each second-countable model.

As before, the images of the source $I$-norm completions form a directed family with dense union, using models that are amenable or retain the locally proper negative-type function, as appropriate. Pullback commutes with evaluation and preserves the $I$-norm. Since each compactly supported target section in a model lifts to the source, the image of its target completion is the closure of the evaluation image of its source completion. Thus the target images also form a directed family with dense union, and the $I$-norm evaluation arrow is the directed limit of the evaluation arrows for the second-countable models. Continuity of $K$-theory gives the conclusion on the $I$-norm completions. Applying the comparison theorem again gives the remaining conclusions.

For general $G$, use the families of $\sigma$-compact open subgroupoids or open reductions from the proof of Theorem~\ref{thm:main}, taking products with the interval. This removes the countability assumption.
\end{proof}

\section*{Statements and Declarations}

\noindent\textbf{Funding.}
This work was supported by the Research Start-up Fund of Jilin University (grant number 419080524100).

\medskip
\noindent\textbf{Declaration of AI use.} 
During the development of this work, the author used ChatGPT (6.2 Sol) to assist with mathematical exploration, proof development, literature identification, and manuscript preparation. The author has critically reviewed and verified the mathematical arguments and takes full responsibility for the content of the manuscript.

%\medskip
%\noindent\textbf{Competing interests.}
%The author has no competing interests to declare.
%
%\medskip
%\noindent\textbf{Data availability.}
%No datasets were generated or analysed during
%the current study.

\end{document}